\documentclass[12pt,letterpaper,leqno]{article}
\usepackage[T1]{fontenc}
\usepackage{lmodern}
\usepackage{amsfonts,amsmath,amssymb,amsthm,mathrsfs}
\usepackage[left=72pt,textwidth=440pt,top=110pt,textheight=600pt,footskip=30pt]{geometry}
\usepackage{microtype}
\usepackage{xcolor}

\usepackage[unicode,hidelinks,hypertexnames=false]{hyperref}
\usepackage{bookmark}
\hypersetup{pdftitle={Weighted and Weak L\'evy-Gromov Isoperimetric Inequalities},pdfauthor={Hao Shi and Bo Wu}}
\allowdisplaybreaks[1]
\newtheorem{thm}{Theorem}[section]
\newtheorem{cor}[thm]{Corollary}
\newtheorem{lem}[thm]{Lemma}
\newtheorem{prp}[thm]{Proposition}

\theoremstyle{definition}
\newtheorem{exa}[thm]{Example}

\theoremstyle{definition}

\numberwithin{equation}{section} \theoremstyle{remark}
\newtheorem{rem}{Remark}[section]

\newenvironment{theorem}{\begin{thm}}{\end{thm}}
\newenvironment{lemma}{\begin{lem}}{\end{lem}}
\newenvironment{proposition}{\begin{prp}}{\end{prp}}
\newenvironment{corollary}{\begin{cor}}{\end{cor}}
\newenvironment{example}{\begin{exa}}{\end{exa}}
\newenvironment{remark}{\begin{rem}}{\end{rem}}

\title{{\bf Weak L\'evy-Gromov isoperimetric inequalities on noncompact manifolds with unbounded Bakry-\'{E}mery curvature }\footnote{Supported in
		part by  NNSFC (12571154).} }

\author{{\bf Hao Shi and Bo Wu}\\\\
	\footnotesize { School  of Mathematical Sciences, Fudan
		University, Shanghai 200433, China}\\
	{\footnotesize E-mail: wubo@fudan.edu.cn}}

\date{}

\begin{document}
	
	\maketitle
	
	\def\R{\mathbb R}
	\def\E{\mathbb E}
	\def\PP{\mathbb P}
	\def\dd{\text{\rm{d}}}
	\def\Ric{\text{\rm{Ric}}}
	\def\supp{\text{\rm{supp}}}
	\def\Var{\text{\rm{Var}}}
	\def\Ent{\text{\rm{Ent}}}
	\def\Hess{\text{\rm{Hess}}}
	\newcommand{\Osc}{\operatorname{Osc}}
	\newcommand{\Capacity}{\operatorname{Cap}}
	\newcommand{\Law}{\mathcal L}
	\newcommand{\vol}{\operatorname{vol}}
	\newcommand{\ind}{\mathbf 1}
	\newcommand{\Acore}{\mathcal A^{\circ}}
	\newcommand{\Eu}{\mathcal E}

	\begin{abstract}
		In this paper, a notion of weak L\'evy--Gromov isoperimetric inequalities is introduced for diffusion operators on complete Riemannian manifolds with variable Bakry-\'Emery curvature bounds, possibly unbounded below. This construction extends the Gaussian-model isoperimetric inequality of Bakry and Ledoux beyond the setting of a uniform curvature lower bound. We also derive corresponding weighted and weak logarithmic Sobolev inequalities and recover the ordinary logarithmic Sobolev inequality for certain manifolds with unbounded Bakry-\'Emery curvature.
		
	\end{abstract}
	
	\vskip 1cm
	
	\section{Introduction}\label{sec:intro}
	Isoperimetric inequalities connect geometric curvature bounds with functional
	inequalities for the diffusion measure. The canonical result is the
	L\'evy--Gromov comparison theorem~\cite{levy,gromov}; in the Gaussian setting,
	the relevant profile is
	$$
	U(r)=\varphi(\Phi^{-1}(r)),\qquad r\in(0,1),\qquad U(0)=U(1)=0,
	$$
	where $\varphi$ and $\Phi$ are respectively the density and distribution
	function of the standard Gaussian law on $\mathbb R$. In particular,
	$$
	U'(r)=-\Phi^{-1}(r),\qquad U(r)U''(r)=-1,\qquad
	\|U\|_\infty=(2\pi)^{-1/2}.
	$$
	Bobkov's functional inequality~\cite{bobkov-functional} states that
	\begin{equation}\label{eq:intro-bobkov}
		U\!\left(\gamma_n(f)\right)
		\leq \int_{\mathbb R^n}
		\sqrt{U(f)^2+|\nabla f|^2}\,\dd\gamma_n,
		\qquad f\in C_b^1(\mathbb R^n;[0,1]),
	\end{equation}
	where $\gamma_n$ is the standard Gaussian distribution $\R^n$.
	Bakry and Ledoux~\cite{bakry-ledoux} extended this estimate to symmetric diffusion generators satisfying the curvature condition $CD(R,\infty)$ for some $R>0$. More precisely, let $(E,\mathcal F,\mu)$ be a probability space, and let $L$ be a
	symmetric diffusion generator with respect to $\mu$. Suppose that its
	carr\'{e} du champ operator
	$$
	\Gamma(f,g):=\frac12\bigl(L(fg)-fLg-gLf\bigr),
	\qquad \Gamma(f):=\Gamma(f,f)
	$$
	satisfies the curvature condition $CD(R,\infty)$ for some $R>0$.
	Then the corresponding inequality takes the form
	\begin{equation}\label{eq:intro-BL}
		U(\mu(f))\leq
		\mu\!\left(\sqrt{U(f)^2+R^{-1}\Gamma(f)}\right).
	\end{equation}
	Consequently,
	\begin{equation}\label{eq:intro-set}
		\sqrt R\,U(\mu(A))\leq \mu^{\partial}(A):=\liminf_{r\downarrow0}\frac{\mu(A_r)-\mu(A)}r,
	\end{equation}
	where $\mu^{\partial}(A)$ is the outer Minkowski content of $A$. The functional and
	set formulations are equivalent under the usual approximation assumptions
	on the underlying metric-measure space~\cite{barthe-maurey}. Moreover,
	\eqref{eq:intro-BL} implies the logarithmic Sobolev inequality
	of Gross~\cite{gross}; the converse implication does not in general
	recover the Gaussian isoperimetric profile~\cite{bakry-ledoux}.
	
Milman~\cite{milman-cdd} established sharp isoperimetric comparisons on
weighted manifolds under curvature--dimension--diameter bounds,
including the spherical and Gaussian models.
Klartag~\cite{klartag-needles} developed a localization method reducing
comparison inequalities on weighted manifolds to one-dimensional
needles. Building on localization and Milman's model comparisons,
Cavalletti and Mondino~\cite{cavalletti-mondino} obtained sharp
isoperimetric inequalities and rigidity results in essentially
nonbranching metric-measure spaces under finite-dimensional
curvature--dimension bounds.
The present semigroup approach retains the Gaussian profile while
allowing a spatially varying curvature lower bound, possibly
unbounded below.


	The uniform lower bound in $CD(R,\infty)$ is restrictive on noncompact
	manifolds. We therefore consider a diffusion generated by
	$$
	L=\Delta+Z,\qquad P_t f(x)=\mathbb E_x[f(X_t)],
	$$
	on a complete connected Riemannian manifold $(M,g)$, where $Z$ is a smooth
	vector field and $(X_t)_{t\geq0}$ is nonexplosive $L$-diffusion process, the associated Bakry-\'Emery
	curvature tensor is
	$$
	\Ric^Z=\Ric-\nabla Z
	$$
	with the convention
	$\Ric^Z(v,v)=\Ric(v,v)-\langle\nabla_vZ,v\rangle$.
	The central hypothesis is a variable lower bound
	\begin{equation}\label{eq:intro-curvature}
		\Ric^Z(x)\geq K(x)g_x,
	\end{equation}
	where $K$ is a continuous function on $M$ and is not assumed to be bounded
	below, $g$ is a Riemannian metric on $M$. Variable curvature bounds of this type have been used to obtain
	gradient, entropy and reverse-gradient estimates for diffusion semigroups;
	see, for example, Wang~\cite{wang}, Cattiaux--Fathi--Guillin
	\cite{cattiaux-fathi-guillin}, and Braun--Habermann--Sturm
	\cite{braun-habermann-sturm}. Related Lyapunov and weighted approaches to
	functional inequalities appear in~\cite{chen-wang,cggw,bobkov-ledoux-weighted,cggr,cgw-weighted}.
	The weak Poincar\'e and weak logarithmic Sobolev frameworks provide a
	natural setting when exponential convergence to equilibrium is unavailable;
	see~\cite{rockner-wang,cgg,bcr}.
	

For a related geometric approach with nonconstant curvature bounds,
Dong, Lin and Lu~\cite{dong-lin-lu} proved Sobolev and isoperimetric
inequalities under asymptotically nonnegative finite-dimensional
Bakry--\'Emery Ricci curvature, using the ABP method and volume
comparison. Their radial curvature assumption and asymptotic volume
ratio differ from the path-dependent curvature coefficients used
here; their results provide related geometric context rather than
a direct implication of the present Gaussian-profile inequalities.


	For a sample path $(X_s)_{0\leq s\leq t}$, define the curvature functionals
	\begin{align}
		S_t&:=\int_0^t K(X_s)\,\dd s,
		&D_t&:=\exp(-2S_t),\label{eq:intro-SD}\\
		A_t&:=2\int_0^t
		\exp\!\left(-2\int_s^tK(X_r)\,\dd r\right)\dd s,
		&B_t&:=2\int_0^tD_s\,\dd s.\label{eq:intro-AB}
	\end{align}
	Hence $B_t$
	is increasing in $t$. If $K\equiv k$, then
	$$
	D_t=e^{-2kt},\qquad
	A_t=B_t=
	\begin{cases}
		(1-e^{-2kt})/k,&k\neq0,\\
		2t,&k=0.
	\end{cases}
	$$
	Thus $A_t$ and $D_t$ replace the deterministic curvature coefficients in
	the constant-curvature Bakry--Ledoux estimate.
	
	The main results in this paper are stated below, the precise regularity assumptions and
	proofs are given in the indicated sections. The assertions are formulated in
	terms of the path-dependent coefficients in~\eqref{eq:intro-SD}--\eqref{eq:intro-AB}.
	
	\begin{theorem}\label{t1.1}[Finite-time equivalences; Theorem~\ref{thm:finite}]
		Assume \emph{(A0)} of Section~\ref{sec:finite}. The following statements are
		equivalent:
		\begin{align}
			&\Ric^Z\ge K g,\label{eq:intro-main-curv}\\
			&P_t(f^2\log f^2)-(P_tf^2)\log(P_tf^2)
			\le 2\mathbb E_x[A_t\Gamma(f)(X_t)],\label{eq:intro-main-ent}\\
			&U(P_tf(x))\le\mathbb E_x
			\sqrt{U(f(X_t))^2+A_t\Gamma(f)(X_t)},\label{eq:intro-main-iso}\\
			&\sqrt{U(P_tf(x))^2+\alpha\Gamma(P_tf)(x)}\notag\\
			&\hspace{1.8em}\le\mathbb E_x\sqrt{U(f(X_t))^2+
				(A_t+\alpha D_t)\Gamma(f)(X_t)},\qquad\alpha\ge0.
			\label{eq:intro-main-finite}
		\end{align}
		Here \eqref{eq:intro-main-ent} holds for positive $f\in C_b^1(M)$,
		whereas \eqref{eq:intro-main-iso}--\eqref{eq:intro-main-finite} hold for
		$f\in C_b^1(M;[0,1])$; all statements hold for $t\ge0$ and $x\in M$.
		They imply, for every Borel set $E$ and $t>0$,
		\begin{equation}\label{eq:intro-main-set}
			U(P_t\mathbf1_E(x))\le \nu_{t,x}^{\partial}(E),\qquad
			\nu_{t,x}(E)=\mathbb E_x[\sqrt{A_t}\,\mathbf1_{\{X_t\in E\}}].
		\end{equation}
		The converse from \eqref{eq:intro-main-set} to
		\eqref{eq:intro-main-iso} requires the additional endpoint-density
		regularity specified in Theorem~\ref{thm:finite}.
	\end{theorem}
	
	When $K\equiv k$, $A_t=(1-e^{-2kt})/k$ and $D_t=e^{-2kt}$
	(with $A_t=2t$ if $k=0$). Thus \eqref{eq:intro-main-finite}
	reduces to the constant-curvature Bakry--Ledoux semigroup inequality.
	For nonconstant $K$, the same Gaussian profile $U$ is retained, while
	the curvature enters through the stochastic coefficients $A_t$ and $D_t$.
	
\begin{remark}
The constant-curvature specialization of
\eqref{eq:intro-main-finite} is the finite-time estimate of
Bakry and Ledoux~\cite[Theorem~2.1]{bakry-ledoux}.
For variable $K$, its deterministic coefficients are replaced by
$A_t$ and $D_t$. The localization results in
\cite{klartag-needles,cavalletti-mondino} concern geometric model
comparison under uniform curvature--dimension bounds; the present
finite-time estimates instead depend on curvature along diffusion paths.
\end{remark}

	Now assume that $L$ is symmetric in $L^2(\mu)$ for an invariant probability
	measure $\mu$, and set
	\begin{equation}\label{eq:intro-main-weight}
		B_\infty=2\int_0^\infty
		\exp\!\left(-2\int_0^sK(X_r)\,\dd r\right)\dd s,
		\qquad w(x)=\mathbb E_x B_\infty.
	\end{equation}
	
	\begin{theorem}\label{t1.2}[Invariant-measure inequality; Theorem~\ref{thm:long}]
		Assume \emph{(A0)}, $\Ric^Z\ge Kg$, $\mu(w)<\infty$, and symmetry of $L$ in $L^2(\mu)$. Then,
		\begin{equation}\label{eq:intro-main-invariant}
			\begin{aligned}
				U(\mu (f))
				&\le\int_M\mathbb E_x\sqrt{U(f(x))^2+B_\infty\Gamma(f)(x)}\,\mu(\dd x)\\
				&\le\int_M\sqrt{U(f)^2+w\Gamma(f)}\,\dd\mu,\quad f\in C_b^1(M;[0,1])
			\end{aligned}
		\end{equation}
	\end{theorem}
	
	Indeed, for the auxiliary process $X^{\mu}$ with initial distribution
	$\mu$, reversibility yields the time-reversal identity
	$\Law_\mu(X_t^{\mu},A_t^{\mu})=\Law_\mu(X_0^{\mu},B_t^{\mu})$;
	the limit $B_t^{\mu}\uparrow B_\infty^{\mu}$ gives \eqref{eq:intro-main-invariant}.
	If $K\equiv k>0$, then $w\equiv k^{-1}$, and
	\eqref{eq:intro-main-invariant} recovers \eqref{eq:intro-BL}.
	In particular, the conclusion does not require a uniform positive
	lower bound for $K$.
	
	As an application, we explore that under which curvature condition, the weighted isoperimetric inequality can derive the Log-Sobolev inequality. Moreover, the weighted isoperimetric inequality also yields weak logarithmic Sobolev
	estimates and, by localization and measure--capacity inequalities,
	the following weak form. Let $\mathcal E(v,v)=\mu(\Gamma(v))$.
	
	\begin{theorem}\label{t1.3}[Weak logarithmic Sobolev inequality;
		Theorem~\ref{thm:wlsi}]
		Under the assumptions of Theorem~\ref{thm:long}, there exists a finite
		nonincreasing function $\beta:(0,\infty)\to(0,\infty)$ such that
		\begin{equation}\label{eq:intro-main-wlsi}
			\operatorname{Ent}_\mu(v^2)
			\le\beta(s)\mathcal E(v,v)+s\operatorname{Osc}_\mu(v)^2,
			\quad s>0,\quad v\in C_b^1(M).
		\end{equation}
		The rate $\beta$ is specified in~\eqref{eq:beta-rate}.
	\end{theorem}
	
	The geometric--functional equivalence of Barthe and Maurey~\cite[Proposition 5]{barthe-maurey}
	provides the starting point for the weighted comparison below; see also
	\cite{bobkov-houdre,bcr-interpolated} for isoperimetric constants and
	measure--capacity inequalities.
	In Section~\ref{sec:weak-iso-equivalence}, we establish equivalent weak isoperimetric inequalities with rate function $
	\beta_*(r)=(1+r-\sqrt{r(r+2)})/{2}$,
	which is universally sharp. Here the remainder is $r\mu(U(f))$, rather than the oscillation term in the
	classical weak Poincar\'e inequality~\cite{rockner-wang}.
	We further derive a quadratic entropy--information inequality as a
	consequence.
	
	The paper is organized as follows. Section~\ref{sec:finite} introduces the
	finite-time semigroup inequalities and the geometric assumptions.
	Section~\ref{sec:equivalence} proves the equivalence theorem.
	Section~\ref{sec:long} derives the invariant measure inequalities,
	the logarithmic
	Sobolev inequalities and the weighted and weak logarithmic
	Sobolev inequalities. Meanwhile we provide some examples. Section~\ref{sec:weak-iso-equivalence} derive the equivalence between weighted and weak isoperimetric inequalities.
	
	\section{Weighted and weak isoperimetric inequalities for Semigroups}\label{sec:finite}
	\subsection{The Bakry--\'Emery curvature condition}
	Recall the preceding definitions of $L, (P_t)_{t\geq 0}, \mu, (E, \mathcal{F}, \mu)$, and use the notation $\int f d\mu=\mu(f)$. Assume that there is a suitable algebra $\mathcal{A}$ of bounded functions on $E$ dense in the $L^2$-domain of $L$, invariant under both $L$ and $P_t$. Assume further that $P_tf\to\int f d\mu$ as $t\to\infty$.
	
	The carr\'e du champ operator $\Gamma$~\cite{bakry-emery} is the symmetric bilinear operator on $\mathcal{A}\times\mathcal{A}$ defined by
	\begin{align*}
		\Gamma(f,g)&=\frac12\{L(fg)-fLg-gLf\}, \qquad f,g\in\mathcal{A}.
	\end{align*}
	We call L a diffusion generator if for every $C^{\infty}$ function $h$ on $\R^k$ and every finite family $F=(f_1,\dots, f_k)$ in $\mathcal{A}$,
	\begin{align*}
		Lh(F)=\nabla h(F)LF+\nabla\nabla h(F)\Gamma(F,F).
	\end{align*}
	The iterated carr\'e du champ operator $\Gamma_2$ is defined by
	\begin{align*}
		\Gamma_2(f,g)&=\tfrac12\{L\Gamma(f,g)-\Gamma(f,Lg)-\Gamma(g,Lf)\}, \qquad f,g\in\mathcal{A}.
	\end{align*}
	Write $\Gamma(f)=\Gamma(f,f)$, and $\Gamma_2(f)=\Gamma_2(f,f)$. We say that $L$ satisfies the curvature--dimension inequality $CD(R,n)$ with curvature $R\in\mathbb{R}$ and dimension $n\geq 1$, if every $f\in\mathcal{A}$ satisfies
	\begin{align*}
		\Gamma_2(f)\geq R\Gamma(f)+\frac{1}{n}(Lf)^2.
	\end{align*}
	In particular, we say that $L$ has Bakry--\'Emery curvature bounded below by $R$ if for every $f\in\mathcal{A}$,
	\begin{align*}
		\Gamma_2(f)\geq R\Gamma(f).
	\end{align*}
	This inequality is also called the curvature condition $CD(R,\infty)$.
	
	For example, the Ornstein--Uhlenbeck operator satisfies the curvature condition with lower bound $1$. However, it satisfies no curvature--dimension condition with any $R\in\mathbb{R}$ and finite dimension parameter $n$~\cite{bakry-ledoux}.
	
	\subsection{Main theorem}
	Let $(M,g)$ be a complete connected $d$-dimensional Riemannian manifold without boundary. Fix $o\in M$, let $\rho$ denote the Riemannian distance on $M$, and write $$
	{\begin{aligned}
			\rho_o(x)=\rho(x,o),\quad x \in M
	\end{aligned}}$$
	Let $Z$ be a smooth vector field on $M$, and let $\Delta$ be the Laplace--Beltrami operator associated with the metric $g$. Consider the nonexplosive diffusion process $(X_t)_{t\ge0}, X_0=x$, generated by $L=\Delta+Z$, and its diffusion semigroup $P_t$. Thus $P_tf(x)=\E_x f(X_t)$. Define
	\begin{align*}
		\Ric^Z(X,Y)=\Ric(X,Y)-\langle\nabla_X Z,Y\rangle, \qquad X,Y\in T_xM, x\in M.
	\end{align*}
	Here $\Ric$ denotes the Ricci curvature tensor. This defines a two-tensor $\Ric^Z$. We write $\Ric^Z\geq f$ if $\Ric^Z(X,X)\geq f|X|^2$ for every $X\in T_xM$.
	
	For a general vector field $Z$, the tensor $\Ric^Z$ need not be symmetric. If $Z$ is a gradient field, write $Z=\nabla V$ with $V\in C^{\infty}(M)$. Then $\langle\nabla_X Z,Y\rangle=\Hess V(X,Y)$, and $\Ric^Z$ is symmetric.
	
	Let $O(M)$ be the orthonormal frame bundle over $M$, and let $\pi:O(M)\rightarrow M$ be the canonical projection. Let $H_1,\ldots,H_d$ be the canonical horizontal vector fields on $O(M)$, and consider the stochastic differential equation
	\begin{equation}
		\label{eq:SDE}
		\left\{
		\begin{aligned}
			&du_t=\sqrt2\sum_{i=1}^{d}H_i(u_t)\circ dW_t^i+H_Z(u_t)\,dt,\qquad t\in[0,\infty), \\
			&u_0=u\in O(M),
		\end{aligned}
		\right.
	\end{equation}
	where $W_t:=(W_t^1,\dots,W_t^d)$ is the $d$-dimensional Brownian motion on a complete filtered probability space $(\Omega, \{\mathcal{F}\}_{t\geq 0}, \mathbb{P})$. The solution on $O(M)$ has generator $\sum_{i=1}^d H_i^2+H_Z$. Then $X_t:=\pi(u_t)$ solves
	\begin{align*}
		dX_t=\sqrt{2}u_t\circ dW_t+Z(X_t)dt, \qquad X_0=x:=\pi(u_0)
	\end{align*}
	Unless otherwise stated, these assumptions remain in force throughout the paper.
	
	Fix  a function $K\in C(M)$, write $K^-=\max\{-K,0\}$.
	Following~\cite{wang}, assume that there exist $C_1>0, C_2\geq 0$ such that
	\begin{align}\label{eq:assumption}
		\Ric\ge -(C_1+C_2\rho_o^2),\quad
		\langle Z,\nabla\rho_o\rangle\le C_1(1+\rho_o),\quad \frac{K^-}{\rho_o^2}\longrightarrow 0 \qquad(\rho_o\to\infty) \tag{{\bf A0}}
	\end{align}
	We refer to this as assumption~(\textbf{A0}). The case $C_2=0$ gives a constant lower bound for the ordinary Ricci curvature; it does not impose a constant lower bound on $\Ric^Z$ or on $K$.
	
	The Gaussian isoperimetric function $U$, defined above on $[0,1]$, satisfies $U'=-\Phi^{-1}$ and $UU''=-1$. Its behavior near zero is given by
	\begin{equation}\label{eq:Mills}
		\lim_{x \to 0}\frac{U(x)}{x\sqrt{-2\log x}}=1.
	\end{equation}
	Set $u_*:=\|U\|_\infty=(2\pi)^{-1/2}$, and define
	\begin{align}
		S_t&=\int_0^t K(X_s)\dd s,&D_t&=e^{-2S_t},\label{eq:SD}\\
		A_t&=2\int_0^t e^{-2\int_s^tK(X_r)\dd r}\dd s,&
		B_t&=2\int_0^tD_s\dd s.\label{eq:AB}
	\end{align}
	Introduce the Feynman--Kac semigroup
	\begin{equation}\label{eq:Qa}
		Q_t^{(a)}v(x)=\E_x\!\left[e^{-aS_t}v(X_t)\right],\qquad a>0.
	\end{equation}
	The generator of $Q_t^{(a)}$ is $L-aK$.
	
	\begin{theorem}\label{thm:finite} Suppose that ${\bf (A0)}$ holds. The following statements $(1)-(4)$ are equivalent.
		\begin{enumerate}
			\renewcommand{\labelenumi}{(\arabic{enumi})}
			\item $\Ric^Z\ge K$.
			
			\item For every $t\ge0$ and positive $f\in C_b^1(M)$,
			\begin{equation}\label{eq:local-entropy}
				P_t(f^2\log f^2)(x)-P_tf^2(x)\log P_tf^2(x)
				\le2\E_x[A_t\Gamma(f)(X_t)].
			\end{equation}
			\item For every $t\ge0$ and $f\in C_b^1(M;[0,1])$,
			\begin{equation}\label{eq:finite0}
				U(P_tf(x))
				\le\E_x\sqrt{U(f(X_t))^2+A_t\Gamma(f)(X_t)}.
			\end{equation}
			\item For every $t\ge0, \alpha\geq 0$ and $f\in C_b^1(M;[0,1])$,
			\begin{equation}\label{eq:finite}
				\sqrt{U(P_tf(x))^2+\alpha\Gamma(P_tf)(x)}
				\le\E_x\sqrt{U(f(X_t))^2+(A_t+\alpha D_t)\Gamma(f)(X_t)}.
			\end{equation}

			We further assume that for every $t>0$ and $x\in M$, the Radon--Nikodym density
			$$
			\beta_{t,x}(y)=\frac{\dd\nu_{t,x}}{\dd\mu_{t,x}}(y)
			=\E_x[\sqrt{A_t}\mid X_t=y]
			$$
			is a strictly positive continuous function. Then $(1)-(4)$ and the following $(5)$ are equivalent.
			\item For every $t>0$ and every Borel set $E$,
			\begin{equation}\label{eq:finite-set}
				U(\mu_{t,x}(E))\le\nu_{t,x}^{\partial}(E).
			\end{equation}
			where $\mu_{t,x}(E)=P_t\ind_E(x)=\mathbb{P}^x(X_t\in E), \nu_{t,x}(E)=\E_x[\sqrt{A_t}\ind_{\{X_t\in E\}}]$.
		\end{enumerate}
	\end{theorem}
	
	\begin{remark}
		\begin{enumerate}
			\item[(1)] When $K\equiv k$, the coefficient becomes $A_t+\alpha D_t=(1-e^{-2kt})/k+\alpha e^{-2kt}$ for $k\ne0$, with value $2t+\alpha$ when $k=0$, recovering the classical constant-curvature case in~\cite[Theorem 2.1]{bakry-ledoux}.
			\item[(2)] Furthermore, $\nu_{t,x}$ is a weighted version of $\mu_{t,x}$ satisfying
			$$
			\nu_{t,x}(\dd y)=\beta_{t,x}(y)\mu_{t,x}(\dd y),\qquad
			\beta_{t,x}(y)=\E_x[\sqrt{A_t}\mid X_t=y].
			$$
			If $\mu_{t,x}(\dd y)=p_t(x,y)\dd\vol_g(y)$ and $\beta_{t,x}$ is continuous, the set-type inequality takes the form
			$$
			U(P_t\ind_E(x))\le\int_{\partial E}\beta_{t,x}(y)p_t(x,y)\dd\sigma_g(y),
			$$
			where $\sigma_g(y)$ is the volume measure on $\partial E$.
			\item[(3)] Theorem 2.3.1 of~\cite{wang} also drives \eqref{eq:local-entropy} is equivalant to $Ric^Z\ge K$.
		\end{enumerate}
		
	\end{remark}
	
	\section{Proof of the main theorem}\label{sec:equivalence}
	In this section, by using lemmas \ref{l6.1}, \ref{lem:set} and \ref{lem:weighted-comparison} in the appendix, we prove Theorem \ref{thm:finite}.
	
	\begin{proof}
		The equivalence of (1) and (2) follows from~\cite[Theorem 2.3.1]{wang}. Taking $\alpha=0$ in (4) gives (3).
		To prove the reverse implication (3)$\Rightarrow$(2), we assume that $g$ satisfies $0<\delta\le g\le M$ for some constants $\delta, M$. Taking $\ell_\varepsilon=\sqrt{2\log(1/\varepsilon)}$.
		By Lemma \ref{l6.1},  we obtain
		$$
		\lim_{\varepsilon\downarrow0}\frac{\ell_\varepsilon}{\varepsilon}
		\{U(\varepsilon P_tg)-P_tU(\varepsilon g)\}
		=P_t(g\log g)-P_tg\log P_tg.
		$$
		Since $\sqrt{a^2+b}\le a+b/(2a)$ for $a>0,b\ge0$, applying (3) to $\varepsilon g$ yields
		$$
		P_t(g\log g)-P_tg\log P_tg
		\le\frac12\E_x\left[A_t\frac{\Gamma(g)}g(X_t)\right].
		$$
		Dominated convergence is justified by $\E_xA_t<\infty$, which follows from (\textbf{A0}) and the exponential moment bound below. Taking $g=v^2$ gives (2) for $v$ bounded away from zero. The replacement $v\mapsto\sqrt{v^2+\delta}$ and $\delta\downarrow0$ gives the result.
		We still need to prove (1)$\Rightarrow$(4), (3)$\Rightarrow$(5), and the conditional converse (5)$\Rightarrow$(3).
		
		(a) \textbf{(1) $~\Rightarrow~$  (4)}.\quad Fix $T\geq 0$. By~\cite[Theorem 2.3.1]{wang} and {\bf (A0)},
		\begin{align}
			&\E_x e^{p\int_0^TK^-(X_r)\dd r}<\infty,\qquad p>0, x\in M,\label{eq:exp}\\
			&|\nabla P_tv(x)|^p\le Q_t^{(p)}(|\nabla v|^p)(x)
			\qquad p\ge1, v\in C_b^1(M).\label{eq:gradient}
		\end{align}
Fix $f\in C_b^1(M;[0,1])$ with
$\varepsilon\le f\le1-\varepsilon$.
		Define
		\begin{align*}
			&g_s=P_{T-s}f, \qquad z_s=\Gamma(g_s), \qquad I_s=A_s+\alpha D_s, \\
			&Y_s=g_s(X_s), \qquad Z_s=z_s(X_s),\\
			&H_s=\sqrt{U(g_s(X_s))^2+I_sz_s(X_s)},\qquad0\le s\le T.
		\end{align*}
		It is enough to show that $\mathbb{E}^xH_s$ is nondecreasing.

		According to It\^o's formula, we get
		\begin{align}\label{eq:ODE}
			&\dd D_s=-2K(X_s)D_s\dd s,\qquad~~~~~
			\dd I_s=(2-2K(X_s)I_s)\dd s. \\
			&\dd Y_s=\sqrt2\langle u_s^{-1}\nabla g_s(X_s),\dd W_s\rangle, ~~
			\dd Z_s=2\Gamma_2(g_s)(X_s)\dd s
			+\sqrt2\langle u_s^{-1}\nabla z_s(X_s),\dd W_s\rangle.\label{eq:finite-YZ}
		\end{align}
		The corresponding quadratic covariations are
		\begin{equation}\label{eq:finite-brackets}
			\begin{aligned}
				&\dd\langle Y\rangle_s=2z_s(X_s)\dd s,\qquad~~~~~~~~~~~
				\dd\langle Z\rangle_s=2|\nabla z_s|^2(X_s)\dd s,\\
				&\dd\langle Y,Z\rangle_s=2\langle\nabla g_s,\nabla z_s\rangle(X_s)\dd s.
			\end{aligned}
		\end{equation}
		Let $H(y,z,l):=\sqrt{U(y)^2+lz}, ~y>\varepsilon,l,z\geq0$, then we have
		\begin{equation}\label{eq:finite-partials}
			\begin{aligned}
				H_y&=\frac{UU'}H,&H_z&=\frac l{2H},&H_l&=\frac z{2H},\\
				H_{yy}&=\frac{((U')^2-1)H^2-(UU')^2}{H^3},&
				H_{zz}&=-\frac{l^2}{4H^3},&H_{yz}&=-\frac{UU'l}{2H^3}.
			\end{aligned}
		\end{equation}
		Applying It\^o's formula to $H_s$ yields
		\begin{align*}
			\dd H_s={}&H_y\dd Y_s+H_z\dd Z_s+H_l\dd I_s
			+\tfrac12H_{yy}\dd\langle Y\rangle_s\\
			&+\tfrac12H_{zz}\dd\langle Z\rangle_s+H_{yz}\dd\langle Y,Z\rangle_s.
		\end{align*}
		By \eqref{eq:ODE}, \eqref{eq:finite-YZ}, \eqref{eq:finite-brackets}, and \eqref{eq:finite-partials}, we obtain
		\begin{equation}\label{eq:mon}\dd H_s=\sigma_s\dd s+\langle\beta_s,\dd W_s\rangle,\end{equation}where
		\begin{equation}\label{eq:drift}\aligned
			&\sigma_s=
			\frac{I_s(\Gamma_2(g_s)-Kz_s)+(U'(g_s))^2z_s}{H_s}
			-\frac{|U(g_s)U'(g_s)\nabla g_s+\frac12I_s\nabla z_s|^2}{H_s^3},\\
			&
			\beta_s=\frac{\sqrt2}{H_s}u_s^{-1}
			\left(U(g_s)U'(g_s)\nabla g_s+\tfrac12I_s\nabla z_s\right)(X_s).\endaligned
		\end{equation}
		When $z_s=0$, we have $\nabla g_s=\nabla z_s=0$ and $\Gamma_2(g_s)=|\Hess g_s|^2\ge0$, this implies that $\sigma_s\ge0$. When $z_s\neq0$,
		according to $(1)$ and Bochner's formula,  we obtain
		$$
		\Gamma_2(g_s)-Kz_s\ge|\Hess g_s|^2\ge\frac{|\nabla z_s|^2}{4z_s}.
		$$
		By~\eqref{eq:drift},
		\begin{equation}\label{eq:finite-positive-drift}\aligned
			\sigma_s&\ge
			\frac{(U')^2z_s+I_s|\nabla z_s|^2/(4z_s)}{H_s}
			-\frac{|UU'\nabla g_s+\tfrac12I_s\nabla z_s|^2}{H_s^3}\\
			&=\frac{I_s}{H_s^3}
			\left((U'(g_s))^2z_s^2+\frac{U^2(g_s)}{4z_s}|\nabla z_s|^2
			-U(g_s)U'(g_s)\langle\nabla g_s,\nabla z_s\rangle\right)\\
			&=\frac{I_s}{H_s^3}
			\left|U'\sqrt{z_s}\,\nabla g_s-\frac{U}{2\sqrt{z_s}}\nabla z_s\right|^2\ge0.\endaligned
		\end{equation}
		
		We choose a sequence of smooth relatively compact domains $D_n\subset M$ such that
		$$
		x\in D_1,\qquad
		\overline{D_n}\subset D_{n+1},\qquad
		\bigcup_{n\ge1}D_n=M,
		$$
		and set
		$\tau_n=\inf\{s\ge0:X_s\notin D_n\}$. Since $-K\le K^-$
		$$\aligned
		I_s&\le(2T+\alpha)\exp\!\left(2\int_0^sK^-(X_r)\dd r\right)\\
		&\le (2T+\alpha)\exp(2T\sup_{z\in \overline D_n}K^-(z))\le\infty,~~~~\forall~0\leq s\leq T\wedge\tau_n.
		\endaligned$$
	Then, it is easy to verify that $\beta$ are $L^2$-integrable. Thus, for any $0\leq r\leq t\leq T\wedge n$, by \eqref{eq:mon} and \eqref{eq:finite-positive-drift}we obtain
$$
H_{t\wedge\tau_n}-H_{r\wedge\tau_n}
=\int_{r\wedge\tau_n}^{t\wedge\tau_n}\sigma_s\dd s
+\int_{r\wedge\tau_n}^{t\wedge\tau_n}\langle\beta_s,\dd W_s\rangle.
$$
Since $\sigma_s\ge0$,
\begin{equation}\label{eq:H}
\E H_{t\wedge\tau_n}\ge\E H_{r\wedge\tau_n}.
\end{equation}

		Set
		$$
		\Xi_T=e^{\int_0^TK^-(X_r)\dd r},\qquad
		N_s=\E_x[\Xi_T\mid\mathcal F_s].
		$$
		By \eqref{eq:exp}, $N_s$ is a nonnegative $L^2$ martingale.
		The case $p=1$ of \eqref{eq:gradient} gives
		\begin{align*}
			|\nabla P_rf(x)|
			&\leq\mathbb{E}^x\!\left[|\nabla f|(X_r)e^{-\int_0^rK(X_v)dv}\right]\\
			&\leq\|\nabla f\|_\infty\mathbb{E}^x
			\exp\left(\int_0^rK^-(X_v)dv\right).
		\end{align*}
		By the Markov property,
		\begin{align*}
			|\nabla P_{t-s}f(X_s)|
			\leq\|\nabla f\|_\infty
			\mathbb{E}^x\!\left[\exp\left(\int_s^tK^-(X_r)dr\right)\middle|\mathcal{F}_s\right].
		\end{align*}
		Thus
		\begin{align}
			\sqrt{I_s}|\nabla P_{T-s}f(X_s)|
			&\le\sqrt{2T+\alpha}\,\|\nabla f\|_\infty
			e^{\int_0^sK^-(X_r)\dd r}\E_x[e^{\int_s^TK^-(X_r)\dd r}\mid\mathcal F_s]\notag\\
			&=\sqrt{2T+\alpha}\,\|\nabla f\|_\infty N_s.\label{eq:finite-paired-bound}
		\end{align}
		Consequently,
		\begin{equation}\label{eq:martingale-control}
			0\le H_s\le u_*+\sqrt{2T+\alpha}\,\|\nabla f\|_\infty N_s.
		\end{equation}
		In addition, doob's inequality gives
		\begin{align}
			\mathbb{E}^x\sup_{0\leq s\leq T}H_s^2
			&\leq2\|U\|_\infty^2
			+2(2T+\alpha)\|\nabla f\|_\infty^2
			\mathbb{E}^x\sup_{0\leq s\leq T}N_s^2 \nonumber\\
			&\leq2\|U\|_\infty^2
			+8(2T+\alpha)\|\nabla f\|_\infty^2\mathbb{E}^x\Xi_T^2
			<\infty. \label{eq:finite-uniform-L2}
		\end{align}
		Since $X_t$ is nonexplosive, $\tau_n\rightarrow\infty(n\rightarrow\infty)$. According to \eqref{eq:finite-uniform-L2} and dominated convergence theorem, we obtain $\E H_t\geq\E H_r$.
		
For general $0\le f\le1$, apply the result to
$f_\varepsilon=\varepsilon+(1-2\varepsilon)f$, then let $\varepsilon\downarrow0$, we finish the proof.

		(b) \textbf{(3)$~\Rightarrow~$ (5)}.\quad For a Borel set $E\subset M$, let $E_r=\{y:\rho(y,E)<r\}$.
		
		Since $A_t>0$ and $\sqrt{A_t}\le\sqrt{2t}\,\Xi_t$, the measure $\nu_{t,x}$ is finite. The definitions show that $\nu_{t,x}$ and $\mu_{t,x}$ are equivalent. Using $\sqrt{a^2+b^2}\le a+b$ in~\eqref{eq:finite0}, we obtain
		\begin{align*}
			U(\mu_{t,x}(f))=U(P_tf(x))
			&\le P_tU(f)(x)+\E_x[\sqrt{A_t}|\nabla f|(X_t)]\\
			&=\mu_{t,x}(U(f))+\int_M|\nabla f|\dd\nu_{t,x}.
		\end{align*}
		Finally the result follows from Lemma~\ref{lem:set}.
		
		(c) \textbf{(5) $~\Rightarrow~$ (3)}.\quad Fix $t>0,x\in M$. Let $\mu_{t,x}=p_t(x,\cdot)\dd\vol_g$. For a relatively compact smooth domain $E$, we get
		$$
		\nu_{t,x}^{\partial}(E)=\int_{\partial E}\beta_{t,x}(y)p_t(x,y)\dd\sigma_g(y).
		$$
		By Lemma~\ref{lem:weighted-comparison} and \eqref{eq:finite-set},
		$$
		U(P_tf(x))\le\int_M\sqrt{U(f(y))^2+\beta_{t,x}(y)^2\Gamma(f)(y)}\,\mu_{t,x}(\dd y).
		$$
		For fixed $y$, conditional Jensen's inequality for the Euclidean norm gives
		$$
		\sqrt{U(f(y))^2+\beta_{t,x}(y)^2\Gamma(f)(y)}
		\le\E_x\!\left[\sqrt{U(f(X_t))^2+A_t\Gamma(f)(X_t)}\mid X_t=y\right].
		$$
		Integrating proves (3).
	\end{proof}
	
	\section{Weighted and Weak L\'evy--Gromov isoperimetric inequalities for invariant measures}\label{sec:long}
	\subsection{Weighted L\'evy--Gromov isoperimetric inequality}
	Throughout the section, we assume in addition that $\mu=m\dd\vol_g$ is an invariant probability measure with smooth strictly positive density and that $P_t$ is symmetric on $L^2(\mu)$:
	$$
	\mu(fP_tg)=\mu(gP_tf),\qquad f,g\in L^2(\mu).
	$$
	Equivalently, $L=m^{-1}\operatorname{div}(m\nabla)$ on $C_c^\infty(M)$. The associated conservative closed form is $\Eu(f,g)=\mu(\langle\nabla f,\nabla g\rangle)$.
	By the spectral theorem,
	\begin{equation}\label{eq:L2-ergodicity}
		P_tf\longrightarrow\mu(f)\quad\hbox{in }L^2(\mu),\qquad f\in L^2(\mu).
	\end{equation}
	Write $X$ for the original process started at $y$, with path law $\PP_y$ and expectation $\E_y$,
	so that $\PP_y(X_0=y)=1$. For an arbitrary initial probability distribution $\eta$, define
	$$
	\PP_\eta:=\int_M\PP_y\,\eta(\dd y),\qquad
	E_{\eta}F:=\int_M \E_yF\,\eta(\dd y).
	$$
	Here $F$ is a nonnegative measurable or integrable functional.
	
	Let $X_t^{\mu}$ denote an auxiliary process with initial distribution $\mu$. It has the same generator $L$
	and semigroup $P_t$ as the original process, and its expectation is denoted by $\E_\mu$.
	More precisely,
	$$
	\E_\mu[F(X_t^{\mu})]:=\int_M\E_y[F(X_t)]\,\mu(\dd y).
	$$
	Invariance of $\mu$ gives $X_s^{\mu}\sim\mu$ for every $s\ge0$. Define the following processes associated with $X_t^{\mu}$:
	$$\aligned
	&S_t^{\mu}=\int_0^tK(X_s^{\mu})\dd s,\quad
	D_t^{\mu}=e^{-2S_t^{\mu}},\\
	&A_t^{\mu}=2\int_0^t e^{-2\int_s^tK(X_r^{\mu})\dd r}\dd s,\quad
	B_t^{\mu}=2\int_0^tD_s^{\mu}\dd s,\quad B_\infty^{\mu}=\sup_{t\ge0}B_t^{\mu}.
	\endaligned
	$$
	Let $\Eu(v,v)=\mu(\Gamma(v))$ is the regular Dirichlet form associated to $L$  with domain $\mathcal D(\Eu)$. Since $B_t$ is nondecreasing in $t$, we may define $B_\infty=\sup_{t\ge0}B_t$, allowing the value $+\infty$ unless further conditions are imposed. We now define
	\begin{equation}\label{eq:W}
		w(y):=\E_yB_\infty=2\int_0^\infty Q_s^{(2)}1(y)\dd s,
		\qquad \mu(w)<\infty.
	\end{equation}
	By Fubini theorem, $\E_\mu B_\infty^{\mu}=\mu(w)$, so $B_\infty^{\mu}<\infty$ almost surely under $\PP_\mu$.
	Define the probability measure $\pi=\Law_\mu(X_0^{\mu},B_\infty^{\mu})$ by
	\begin{equation}\label{eq:joint-law}
		\pi(\psi)=\int_M\E_y[\psi(y,B_\infty)]\,\mu(\dd y)
	\end{equation}
	for bounded Borel measurable functions $\psi$.
	
	\begin{theorem}\label{thm:long}
		Suppose that {\bf (A0)} and \eqref{eq:W} hold. If $\Ric^Z\ge K$, then every $f\in C_b^1(M;[0,1])$, we have
		\begin{align}
			U(\mu(f))
			&\le \int_M\E_y
			\sqrt{U(f(y))^2+B_\infty\Gamma(f)(y)}\,\mu(\dd y)\notag\\
			&\leq\int_M\sqrt{U(f(y))^2+w\Gamma(f)(y)}\dd\mu.
			\label{eq:long-iso}
		\end{align}
		Moreover,
		\begin{equation}\label{eq:stationary-iso-limit}
			\lim_{t\to\infty}\E_\mu
			\sqrt{U(f(X_t^{\mu}))^2+A_t^{\mu}\Gamma(f)(X_t^{\mu})}
			=\int_M\E_y
			\sqrt{U(f(y))^2+B_\infty\Gamma(f)(y)}\,\mu(\dd y).
		\end{equation}
	\end{theorem}
	
	\begin{proof} For any $0\le s\le T$, define $Y_s^{\mu}:=
		X_{T-s}^{\mu}$. According to the symmetry of the process, we know that
		\begin{align}\label{eq:fanyan}
			(X_s^{\mu})_{0\le s\le T}\overset d=(Y_s^{\mu})_{0\le s\le T}, \qquad\text{under }\PP_\mu.
		\end{align}
		For a fixed path $\omega$,
		\begin{align*}
			2\int_0^T\exp\!\left(-2\int_u^TK(\omega(T-r))\dd r\right)\dd u&=2\int_0^T\exp\!\left(-2\int_0^{T-u}K(\omega(v))\dd v\right)\dd u\\
			&=2\int_0^T\exp\!\left(-2\int_0^sK(\omega(v))\dd v\right)\dd s.
		\end{align*}
		Thus time reversal transforms $A_t$ into $B_t$, and \eqref{eq:fanyan} gives
		\begin{equation}\label{eq:reversal}
			\Law_\mu(X_T^{\mu},A_T^{\mu})
			=\Law_\mu(X_0^{\mu},B_T^{\mu}).
		\end{equation}
		Integrating two sides in \eqref{eq:finite0} with respect to $\mu$ and applying~\eqref{eq:reversal}, we obtain
		\begin{equation}\label{eq:stationary-finite}
			\mu(U(P_tf))
			\le\E_\mu\sqrt{U(f(X_t^{\mu}))^2+A_t^{\mu}\Gamma(f)(X_t^{\mu})}
			=\E_\mu\sqrt{U(f(X_0^{\mu}))^2+B_t^{\mu}\Gamma(f)(X_0^{\mu})}.
		\end{equation}
		Since $B_t^{\mu}$ is nondecreasing in $t$, the monotone convergence theorem applied to \eqref{eq:stationary-finite} yields \eqref{eq:stationary-iso-limit}.
		
		Letting $t\to\infty$ in~\eqref{eq:stationary-finite}, we obtain the first inequality of \eqref{eq:long-iso}. Finally, Jensen's inequality gives
		$$
		\E_y\sqrt{U(f(y))^2+B_\infty\Gamma(f)(y)}
		\le\sqrt{U(f(y))^2+w(y)\Gamma(f)(y)},
		$$
		and integration proves the second inequality.
	\end{proof}

	\begin{remark}\label{prop:weight-criterion} Condition~\eqref{eq:W} can be verified using an auxiliary function. Suppose, for example, that there exist $h\in C^2(M)$ and $c_0>0$ such that
		\begin{equation}\label{eq:weak-Lyapunov}
			h\ge1,\qquad\mu(h)<\infty,\qquad (L-2K)h\le-c_0,
		\end{equation}
		Then $w(x)\le2h(x)/c_0$ for every $x$, in particular, $\mu(w)<\infty$. Indeed, apply It\^o's formula up to $t\wedge\tau_n$, where $\tau_n$ are exit times from a relatively compact exhaustion. Nonnegativity of the terminal term gives $c_0\E_x\int_0^{t\wedge\tau_n}D_s\dd s\le h(x)$. Fatou's lemma, followed by $t\to\infty$, proves the bound.
	\end{remark}
	
	\begin{lemma}\label{lem:weight-regularity}
		Under the assumptions of Theorem~\ref{thm:long},
		if $K\in C(M)$.
		Then $w<\infty$ and
		\begin{equation}\label{eq:weight-resolvent}
			w\in C(M),\qquad (2K-L)w=2,
		\end{equation}
		where the equality holds in the distributional sense.
		Moreover, $\beta_\infty\in C(M)$.
		If $K$ is smooth, then $w$ is smooth as well.
	\end{lemma}
	
	\begin{proof}
		Let $(D_n)_{n\geq1}$ be a smooth relatively compact
		exhaustion of $M$ with exit times $\tau_n$, and set
		$$
		w_n(x):=2\mathbb E_x\int_0^{\tau_n}
		e^{-2\int_0^tK(X_s)\,\mathrm ds}\,\mathrm dt
		$$
		is nondecreasing and $$
		w_n\uparrow w,\qquad
		w_n\to w\quad\text{in }L^1_{\mathrm{loc}}(M).
		$$
		According to the localized Feynman--Kac formula and $K\in L^\infty(D_n)$, we obtain
		$$
		(2K-L)w_n=2
		\quad\text{in }\mathcal D'(D_n),
		$$
		where $\mathcal D'(D_n)$ is the dual space of $\mathcal D(D_n)$.
		Consequently, $(2K-L)w=2$ in $\mathcal D'(M)$.
		By local elliptic regularity and Sobolev embedding,
		$w$ admits a continuous representative $\widetilde w$.
		
		By the continuity of the diffusion laws with respect
		to the initial point and Fatou's lemma, $w$ is
		lower semicontinuous, so that $w\leq\widetilde w$.
		Conversely, by the Markov property and the existence
		of transition densities,
		$$
		w(x)\geq
		\mathbb E_x\left[
		e^{-2\int_0^tK(X_s)\,\mathrm ds}\widetilde w(X_t)
		\right].
		$$
		Letting $t\downarrow0$ and applying Fatou's lemma
		gives $w\geq\widetilde w$.
		Hence $w=\widetilde w\in C(M)$ and $w>0$.
		
		Let
		$$
		u_n(x):=\mathbb E_x(B_n\wedge n),\qquad
		v_n(x):=\mathbb E_x\sqrt{B_n\wedge n}.
		$$
		Since $u_n$ and $v_n$ are expectations of bounded
		continuous path functions, $u_n,v_n\in C(M)$.
		Moreover, $u_n\uparrow w$ and
		$$
		0\leq\beta_\infty-v_n
		\leq\sqrt{w-u_n}.
		$$
		By Dini theorem, $u_n\to w$ locally uniformly,
		and hence $v_n\to\beta_\infty$ locally uniformly.
		Thus $\beta_\infty\in C(M)$.
		Finally, if $K$ is smooth, the smoothness of $w$
		follows from elliptic regularity.
	\end{proof}

	We now give the set-type weighted isoperimetric inequality for the invariant measure. For a positive function $h$ on $M$, define $\nu_h(dy):=h(y)\mu(\dd y)$ and let
	\begin{equation}\label{eq:beta-infty}
		\beta_\infty(y)=\E_y\sqrt{B_\infty}.
	\end{equation}
	Thus $\nu_{\beta_\infty}(E)=\E_\mu[\sqrt{B_\infty^{\mu}}\ind_{\{X_0^{\mu}\in E\}}]$.
	Cauchy-Schwarz inequality implies
	$0<\beta_\infty\le\sqrt w$ holds $\mu$-a.s.,  then $\mu(\beta_\infty)\le\sqrt{\mu(w)}$. Consequently, when $\mu(w)<\infty$, $\nu_\infty$ is finite and equivalent to $\mu$.
	
	\begin{corollary}\label{cor:long-set}
		Under the assumptions of Theorem~\ref{thm:long}, for every Borel set $E\subset M$,
		\begin{equation}\label{eq:long-set}
			U(\mu(E))\le\nu_{\beta_\infty}^\partial(E):
			=\liminf_{r\downarrow0}\frac1r\int_{E_r\setminus E}\beta_\infty\dd\mu.
		\end{equation}
		In particular, then $U(\mu(E))\le\nu_{\sqrt w}^\partial(E)$.
	\end{corollary}
	\begin{proof}
		Applying $\sqrt{a^2+b^2}\le a+b$ to~\eqref{eq:long-iso} for $a=U(f(y))$ and $b=\sqrt{B_\infty\Gamma(f)}$ gives
		$$
		U(\mu f)\le\mu(U(f))+\int_M\beta_\infty|\nabla f|\dd\mu.
		$$
		By Lemma~\ref{lem:set}, we get the first assertion. The second one follows from $\beta_\infty\le\sqrt w$.
	\end{proof}
	
	\begin{remark}\label{prop:limit}
		Stationary time reversal gives
		$$
		\mathbb E_\mu\!\left[
		\sqrt{A_t^{\mu}}\,\mathbf1_{\{X_t^{\mu}\in E\}}
		\right]
		=
		\mathbb E_\mu\!\left[
		\sqrt{B_t^{\mu}}\,\mathbf1_{\{X_0^{\mu}\in E\}}
		\right].
		$$
		Consequently, monotone convergence yields
		$$
		\nu_\infty(E)
		=
		\lim_{t\to\infty}
		\mathbb E_\mu\!\left[
		\sqrt{A_t^{\mu}}\,\mathbf1_{\{X_t^{\mu}\in E\}}
		\right]
		=
		\lim_{t\to\infty}
		\int_M\nu_{t,x}(E)\,\mu(dx).
		$$
	\end{remark}
	
	In the following, as an application of Theorem \ref{thm:long}, we will derive the Log-Sobolev inequality/ weak  Log-Sobolev inequality under different curvature conditions.
	
	\subsection{Application: The Log-Sobolev Inequality}
	\begin{corollary}\label{cor:LSI1}
		Under the assumptions of Theorem~\ref{thm:long}. If $\|w\|_\infty<\infty$, then
		\begin{equation}\label{eq:LSI1}
			Ent_{\mu}(g^2)\le 2B\Eu(g,g),\qquad g\in C_b^1(M;[0,1]),
		\end{equation}
		where $B:=\|w\|_\infty$.
	\end{corollary}
	\begin{proof}
		By \eqref{eq:long-iso} we obtain
		\begin{equation}
			U(\mu(f))
			\leq\int_M\sqrt{U(f(y))^2+B\Gamma(f)(y)}\dd\mu.
		\end{equation}
		First suppose that $0<\delta\le f\le C$ and set $g=f^2$. Applying \eqref{eq:long-iso} with $f=\varepsilon g$ gives
		$$
		U(\varepsilon\mu(g))-\mu(U(\varepsilon g))
		\le\mu\big(
		\sqrt{U(\varepsilon g)^2+B\varepsilon^2\Gamma(g)}
		-U(\varepsilon g)
		\big).
		$$
		Applying $\sqrt{a^2+b}-a\le\frac{b}{2a}$ with $a=U(\varepsilon g)$ and $b=B\varepsilon^2\Gamma(g)$, we get
		$$
		U(\varepsilon\mu(g))-\mu(U(\varepsilon g))
		\le\frac{B\varepsilon^2}{2}\mu\!\left(\frac{\Gamma(g)}{U(\varepsilon g)}\right).
		$$
		According to Lemma \ref{l6.1}, multiply by $\frac{\sqrt{2\log(1/\varepsilon)}}{\varepsilon}$ and let $\varepsilon\downarrow0$, we have
		$$
		\Ent_\mu(g)\le\frac{B}{2}\mu\!\left(\frac{\Gamma(g)}g\right)
		=2B\mu(\Gamma(f)).
		$$
		For general $f$, we apply this to $\sqrt{f^2+\delta}$ and let $\delta\downarrow0$. Then the dominated convergence theorem implies the result.
	\end{proof}
	
	\begin{remark}\label{prop:LSI2} $(1)$ If $\Ric^Z\ge k_0g$ for some constant $k_0>0$, then taking $K\equiv k_0$ in \eqref{eq:W} gives $w\equiv k_0^{-1}$. Corollary~\ref{cor:LSI1} then recovers the logarithmic Sobolev inequality, consistent with Bakry and Ledoux's results.
		
		$(2)$ Boundedness of $w$ does not imply that $\Ric^Z$ is bounded.	
	\end{remark}
	The  following example demonstrates that the associated function $w$ is bounded even though $\Ric^Z$ is unbounded from below.	
	
	\begin{example}\label{ex:gaussian}
		We define the following diffusion operator on $\mathbb{R}$
		\begin{equation}\label{eq:ex1}
			L_a=\partial_x^2-V_a'(x)\partial_x,
		\end{equation}
		where $V_a(x)=\frac{x^2}{2}-aF_s(x)$, $a>0$, and
		$F_s(x)=\int_0^x\sin(r^2)\dd r$.
		
		Write $\mu_a(\dd x)=\mathcal Z_a^{-1}e^{-V_a(x)}\dd x$, with $\mathcal Z_a$ is the normalization constant. Then the diffusion operator is symmetric with respect to $\mu_a$, and its Bakry--\'Emery curvature is
		$$
		K_a(x)=V_a''(x)=1-2ax\cos(x^2),\qquad
		\inf_\R K_a=-\infty,\qquad K_a^-(x)/x^2\to0.
		$$		
		It is easy to check that assumption (A0) holds for every fixed $a>0$.
		
		Let $X_t$ be the diffusion process associated to the generator $L_a$ starting from $x$. For any $f\in C_b^1(M,[0,1])$, define
		$$
		Q_{a,t}^{(2)}f(x)
		=\E_x\!\left[e^{-2\int_0^tK_a(X_s)\dd s}f(X_t)\right],\qquad
		w_a(x)=2\int_0^\infty Q_{a,t}^{(2)}1(x)\dd t.
		$$
		Taking
		\begin{equation}\label{eq:ex1-H}
			q_a(x)=\frac{4a}{5}\int_0^x\cos(r^2)\dd r-\frac{8a}{5}\int_0^x\sin(r^2)\dd r,\qquad
			H_a(x)=\exp\!\left(q_a(x)+\frac{24a}{5}\right).
		\end{equation}
		Then $H_a\in C^\infty(\R)$ and $1\le H_a\le e^{48a/5}$. In particular, $\mu_a(H_a)<\infty$.
		Direct calculation gives
		$$
		q_a'=\frac{4a}{5}\bigl(\cos(x^2)-2\sin(x^2)\bigr),\qquad
		q_a''-xq_a'=-4ax\cos(x^2).
		$$
		Consequently,
		\begin{align}
			\frac{(L_a-2K_a)H_a}{H_a}
			&=q_a''-xq_a'+(q_a')^2+a\sin(x^2)q_a'-2K_a\notag\\
			&=-2+(q_a')^2+a\sin(x^2)q_a'.\label{eq:ex1-cancellation}
		\end{align}
		Then
		$$
		(q_a')^2+a\sin(x^2)q_a'
		\le\frac{4+2\sqrt5}{5}a^2.
		$$
		Hence, when
		\begin{equation}\label{eq:ex1-small-range-lyapunov}
			0<a<a_*:=\sqrt{\frac{10}{4+2\sqrt5}},
		\end{equation}
		we have $(L_a-2K_a)H_a\le-\lambda_aH_a\le-\lambda_a$, where $$
		\lambda_a:=2-\frac{4+2\sqrt5}{5}a^2>0.$$
		This verifies the condition in Remark~\ref{prop:weight-criterion}.
		It follows that
		\begin{equation}\label{eq:ex1-general-uniform-weight}
			0<w_a(x)\le\frac{2H_a(x)}{\lambda_a}
			\le\frac{2e^{48a/5}}{\lambda_a},\qquad x\in\R.
		\end{equation}
		Corollary \ref{cor:LSI1} implies the
		logarithmic Sobolev inequality for $\mu_a$ holds.
	\end{example}
	
	Now, suppose that Forthe weighted function $w$ is unbounded. Can we still obtain the
	logarithmic Sobolev inequality?  Proposition \ref{prop:boundary-average} gives an affirmative answer.
	
	For $v\in(0,1)$, define
	$$
	I_\mu(v)=\inf\big\{\int_{\partial E}m\,\dd\sigma_g:E\text{ is a smooth relatively compact domain},
	\ \mu(E)=v\big\}.
	$$
	
	\begin{proposition}\label{prop:boundary-average}
		Under the assumptions of Theorem~\ref{thm:long}, suppose that there exists a constant $A<\infty$ such
		that for each $v\in(0,1)$, there exists a sequence of smooth relatively compact domains
		$\{E_{v,j}\}_{j\geq1}$ satisfying
		\begin{align}
			& \mu(E_{v,j})=v,\qquad
			\int_{\partial E_{v,j}}m\,\dd\sigma_g\longrightarrow I_\mu(v)~~~\text{as}~~j\rightarrow\infty,
			\label{eq:minimizing-sequence}\\
			&\limsup_{j\to\infty}\frac{\int_{\partial E_{v,j}}\sqrt w\,m\,\dd\sigma_g}{\int_{\partial E_{v,j}}m\,\dd\sigma_g}\le A.
			\label{eq:boundary-average}
		\end{align}
		Then $\mu$ satisfies the logarithmic Sobolev inequality with
		$C_{\rm LS}\le A^2$.
	\end{proposition}
	
	\begin{proof}
By Lemma~\ref{lem:weight-regularity}, $\sqrt w\,m$ is
continuous. For relatively compact smooth domains its outer
Minkowski content equals its boundary integral. Thus
Corollary~\ref{cor:long-set} gives

		$$U(v)=U(\mu(E_{v,j}))\le\nu_{\sqrt w}^\partial(E_{v,j})=\int_{\partial E_{v,j}}\sqrt w\,m\,\dd\sigma_g.$$
		Combining the above inequality with \eqref{eq:minimizing-sequence} and \eqref{eq:boundary-average}, we obtain
		$U(v)\le A I_\mu(v)$. Then every smooth relatively compact domain
		$E$ satisfies
		$$
		U(\mu(E))\le A I_\mu(\mu(E))\le A \int_{\partial E}m\,\dd\sigma_g .
		$$
		Applying Lemma~\ref{lem:weighted-comparison} with $\eta=\mu$ and
		$b\equiv A$, we obtain
		$$
		U(\mu(f))\le\mu\sqrt{U(f)^2+A^2\Gamma(f)},
		\qquad f\in C_b^1(M;[0,1]).
		$$
		According to Corollary \ref{cor:LSI1}, $\Ent_\mu(f^2)\le2A^2\Eu(f,f)$ holds.
	\end{proof}
	
	Next, We give an example satisfing the condition of proposition \ref{prop:boundary-average} with unbounded $w$.
	
	\begin{example}\label{ex:product} For any $0<\kappa\leq10^{-4}$, we define the following diffusion operator on $\mathbb{R}^2$
		\begin{equation}\label{eq:product-generator}
			L=\partial_x^2+\partial_y^2-\kappa x\partial_x
			-[y+\kappa^2(\sin y+y\cos y)]\partial_y.
		\end{equation}
		Then its symmetric invariant probability measure is $\mu=\gamma_\kappa\otimes\nu$,
		where
		\begin{align*}
			\gamma_\kappa(\dd x)&=g_\kappa(x)\,\dd x,
			&g_\kappa(x)&=\sqrt{\frac\kappa{2\pi}}e^{-\kappa x^2/2},\\
			\nu(\dd y)&=n(y)\,\dd y,
			&n(y)&=\mathcal Z^{-1}e^{-V(y)},
		\end{align*}
		Where $V(y)=\frac{y^2}{2}+\kappa^2y\sin y$ and $\mathcal Z=\int_{\R}e^{-V(y)}\dd y$. The associated Bakey-\'{E}mery curvature
		$$\aligned
		\Ric^Z(x,y)&=\lambda_{\min}\big(\Hess\mathcal V\big)
		=\lambda_{\min}\begin{pmatrix}
			\kappa&0\\
			0&1+\kappa^2(2\cos y-y\sin y)
		\end{pmatrix}\\&=\min\{\kappa,\,1+\kappa^2(2\cos y-y\sin y)\}:=k(y).
		\endaligned$$
		Let $L=L_x+L_y$, where $L_y=\partial_y^2-V'\partial_y$. Let $Y_t$ be the diffusion process generated by
		$L_y$, $Y_0=R>0$, then
		\begin{equation}\label{eq:actual-W}
			W(y)=2\int_0^\infty\E_y
			\exp\!\left(-2\int_0^t k(Y_s)\,\dd s\right)\dd t.
		\end{equation}
		Then the weight function $w(x,y)=W(y)$
		with $\nu(W)<\infty$ and $\sup_\R W=\infty$. Moreover, the assumptions of Theorem~\ref{thm:long} hold and
		$\inf K=-\infty$, and
		\eqref{eq:boundary-average} hold with
		\begin{equation}\label{eq:product-A}
			A=\nu(\sqrt W)<\infty.
		\end{equation}
		By Proposition \ref{prop:boundary-average}, the associated logarithmic Sobolev inequality holds.
	\end{example}
	
	\begin{proof}
		It is enough to prove that $\nu(W)<\infty, ~\sup_\R W=\infty$ and $A=\nu(\sqrt W)$.
		
		$(a)$ 	We set $h(y)=e^{\frac{\kappa y^2}{4}}$. Then $h\ge 1$ and $\nu(h)<\infty$. 
Using $k(y)\ge\kappa-\kappa^2(2+|y|)$, we obtain
\begin{align*}
\frac{(L_y-2k)h}{h}
&\le-\frac{3\kappa}{2}+4\kappa^2
-\left(\frac\kappa2-\frac{\kappa^2}4-\frac{\kappa^3}2\right)y^2
+\left(2\kappa^2+\frac{\kappa^3}2\right)|y|\\
&\le-\frac{3\kappa}{2}+4\kappa^2+32\kappa^3
-\left(\frac{3\kappa}{8}-\frac{\kappa^2}4-\frac{\kappa^3}2\right)y^2
\le-\kappa,
\end{align*}
where $4\kappa^2|y|\le\kappa y^2/8+32\kappa^3$
and $0<\kappa\le10^{-4}$.
Thus $h\ge 1$ gives
		$$
		(L_y-2k)h\le-\kappa h\le-\kappa.
		$$
		Thus \eqref{eq:weak-Lyapunov} yields $\nu(W)<\infty$.
		
		$(b)$ For any $y\in \R$, let
		$$
		\zeta(y)=(\max\{\sin y,0\})^3,\qquad
		c_\zeta=
		\frac{\int_0^{2\pi}\zeta(s)(1+\kappa^2\cos s)^{-1}\,\dd s}
		{\int_0^{2\pi}(1+\kappa^2\cos s)^{-1}\,\dd s}>0,
		$$
		and define
		$$
		\chi(y)=\int_0^y\frac{\zeta(s)-c_\zeta}{1+\kappa^2\cos s}\,\dd s.
		$$
		Then $\chi$ is a periodic function. In particular,
		$\chi$, $\chi'$ and $\chi''$ are bounded. A direct calculation gives
		$$
		L_y\chi=-y\zeta(y)+c_\zeta y+b(y),
		$$
		where $
		b(y):=\chi''(y)-\kappa^2\,\chi'(y)\sin y$ is bounded. Applying It\^o's formula with $\chi(Y_t)$ implies
		$$\aligned
		\chi(Y_t)-\chi(R)
		&=
		\int_0^t(L_y\chi)(Y_s)\,ds
		+\sqrt2\int_0^t\chi'(Y_s)\,dB_s,\\
		&=-\int_0^tY_s\zeta(Y_s)\,ds+c_\zeta\int_0^tY_s\,ds+\int_0^tb(Y_s)\,ds+\sqrt2\int_0^t\chi'(Y_s)\,dB_s.\endaligned
		$$
		Taking the expectation of the above inequality, we have
		$$
		\mathbb E_R\int_0^tY_s\zeta(Y_s)\,ds
		=c_\zeta\int_0^t\mathbb E_RY_s\,ds
		-\mathbb E_R\chi(Y_t)+\chi(R)
		+\int_0^t\mathbb E_Rb(Y_s)\,ds.
		$$
		Since $\chi(y)$ and $b(y)$ are bounded, we obtain
		\begin{equation}\label{eq:periodic-ito}
			\E_R\int_0^tY_s\zeta(Y_s)\,\dd s
			\ge c_\zeta\int_0^t\E_RY_s\,\dd s
			-2\|\chi\|_\infty-t\|b\|_\infty.
		\end{equation}
		Next, we will estimate $\int_0^t\E_RY_s\,\dd s$.
		
		By using $2\kappa^2 |y|\le(1-\kappa^2)y^2+\frac{\kappa^4}{1-\kappa^2}$, we have
		\begin{equation}\label{eq:y^2(1)}
			\begin{aligned}
				L_y(y^2)&=2-2y^2-2\kappa^2y\sin y-2\kappa^2y^2\cos y
				\le2-2(1-\kappa^2)y^2+2\kappa^2|y| \\
				&\le3-(1-\kappa^2)y^2.
			\end{aligned}			
		\end{equation}
		Applying It\^o's formula to $Y_t^2$ and then integrating with the both side, we have
		$$
		\E_RY_s^2=R^2+\int_0^s\E_R[L_y(y^2)(Y_u)]\,du.
		$$
		Combining this with \eqref{eq:y^2(1)}, we obtain
		$$
		\frac{d}{ds}\E_RY_s^2\le3-(1-\kappa^2)\E_RY_s^2.
		$$
		By Gronwell inequality,
		$$
		\E_RY_s^2\le e^{-(1-\kappa^2)s}R^2+
		\frac3{1-\kappa^2}(1-e^{-(1-\kappa^2)s})<R^2+4.
		$$
		By Jensen inequality,
		\begin{equation}\label{eq:Y_s bound}
			\E_R|Y_s|<\sqrt{R^2+4}\le R+2.
		\end{equation}
		
		In addition, Applying It\"{o} formula to $e^sY_s$, we obtain
		\begin{align*}
			\E_RY_s
			&=e^{-s}R-\kappa^2\int_0^se^{-(s-u)}
			\E_R[\sin Y_u+Y_u\cos Y_u]\,\dd u\\
			&\geq e^{-s}R-\kappa^2\int_0^se^{-(s-u)}
			\E_R[1+|Y_u|]\,\dd u.
		\end{align*}
		According to \eqref{eq:Y_s bound}, we have
		$$\E_RY_s\ge e^{-s}R-\kappa^2(R+3)(1-e^{-s})
		\ge d_0R-3\kappa^2,\qquad 0\le s\le2,$$
		where $d_0=e^{-2}/2$. Combining this with \eqref{eq:periodic-ito}, we know that for each $1\le t\le2$
		$$
		\E_R\int_0^tY_s\zeta(Y_s)\,\dd s\ge c_\zeta d_0R-C
		$$
		for a constant $C$ independent of $R$ and $t$. According to the definition of $k$, we obtain
		\begin{equation}\label{eq:clipped-upper}
			k(y)\le1+2\kappa^2-\kappa^2y\zeta(y),\qquad y\in\R.
		\end{equation}
		Thus
		$$
		\E_R\int_0^t k(Y_s)\,\dd s\le C_1-\kappa^2c_\zeta d_0R,
		\qquad1\le t\le2.
		$$
		Jensen inequality and \eqref{eq:actual-W} give
		\begin{equation}\label{eq:W-lower}
			W(R)\ge2\int_1^2\E_R e^{-2\int_0^t k(Y_s)\,\dd s}\,\dd t
			\ge2e^{-2C_1}e^{2\kappa^2c_\zeta d_0R}\longrightarrow\infty.
		\end{equation}
		
		$(c)$ Let $F_\nu$ denote the distribution function of $\nu$ and let
		$T=F_\nu^{-1}\circ\Phi$. We have $\|T'\|_\infty
		=\sup_{y\in\R}\frac{U(F_\nu(y))}{n(y)}$. In the following, we will first show that $\|T'\|_\infty$ is bounded.
		
		According to $\kappa^2|y|\le\frac{y^2}{4}+\kappa^4
		$, we have $V(y)\ge\frac{y^2}{2}-\kappa^2y\ge\frac{y^2}{4}-\kappa^4$. Thus
		$$
		\mathcal{Z}
		=\int_{\mathbb R}e^{-V(y)}\,dy
		\le e^{\kappa^4}\int_{\mathbb R}e^{-y^2/4}\,dy
		=2\sqrt\pi\,e^{\kappa^4}<6.
		$$
		When $|y|\le2$, $V(y)
		=\frac{y^2}{2}+\kappa^2y\sin y
		\le\frac{y^2}{2}+\kappa^2|y|
		\le2+2\kappa^2
		\le\frac{17}{8}$. Thus $
		n(y)=\frac{e^{-V(y)}}{\mathcal{Z}}
		\ge\frac16e^{-17/8}$ for $|y|\le2$. Then we get
		$$
		\frac{U(F_\nu(y))}{n(y)}\le\frac{6e^{\frac{17}{8}}}{\sqrt{2\pi}},\qquad |y|\le2.
		$$
		When $y\ge2$,
		$|\sin y+y\cos y|
		\le1+y\le\frac32y$. Then we have $3y/4\le V'(y)\le5y/4$.
		Let $p(y)=\nu([y,\infty))$. Using the lower bound on $V'$ over
		$[y,\infty)$ and the upper bound over $[y,y+1/y]$, we obtain
		$$
		\begin{aligned}
			\frac{p(y)}{n(y)}
			&=\int_y^\infty e^{-[V(u)-V(y)]}\,du=\int_{y}^{\infty}e^{-\int_{y}^{u}V'(r)\,dr}\,du
			\le\int_y^\infty e^{-3y(u-y)/4}\,du
			=\frac4{3y},\\
			\frac{p(y)}{n(y)}
			&\ge\int_y^{y+\frac{1}{y}}e^{-[V(u)-V(y)]}\,du\ge\int_y^{y+\frac{1}{y}}e^{-\int_{y}^{y+\frac{1}{y}}\frac{5}{4}r\,dr}\,du
			\ge\frac{e^{-2}}y.
		\end{aligned}
		$$
		Since $\mathcal Z<6$ and $\kappa^2\le1/16$, we have
		$$
		\log\frac1{p(y)}
		\le V(y)+\log\mathcal Z+\log y+2
		\le\frac{y^2}{2}+\frac y{16}+\log6+\log y+2
		\le2y^2.
		$$
		Since $U(1-p)=U(p)$ and
		$U(p)\le p\sqrt{2\log(1/p)}$, we obtain
		$$
		\frac{U(F_\nu(y))}{n(y)}
		=\frac{U(p(y))}{n(y)}
		\le\frac{p(y)}{n(y)}
		\sqrt{2\log\frac1{p(y)}}
		\le2y\frac{p(y)}{n(y)}
		\le\frac83,\quad \forall y\geq2.
		$$
		As $V$ is even, $n(-y)=n(y)$ and $F_\nu(-y)=1-F_\nu(y)$,
		so the same estimate holds for $y\le-2$.
		Combining this with the estimate on $[-2,2]$ implies
		$$
		\|T'\|_\infty
		=\sup_{y\in\R}\frac{U(F_\nu(y))}{n(y)}
		\le\max\left\{\frac{6e^{17/8}}{\sqrt{2\pi}},\frac83\right\}
		<\kappa^{-1/2}.
		$$
		
		Next, it is enough to prove that \eqref{eq:product-A}. Define
		$$
		S(z_1,z_2):=(z_1/\sqrt\kappa,T(z_2)),\qquad z_1, z_2\in\mathbb{R}.
		$$
		Thus $S$ pushes $\gamma_2$ onto
		$\mu$ and is $\kappa^{-1/2}$-Lipschitz.
		Taking a Borel set $E$ on $\mathbb{R}^2$ such that $D:=S^{-1}(E)$. Then $\gamma_2(D)=\mu(E)$. For $r,\delta>0$, we take
		$$
		E_r=\{x: \rho(x, E)<r\},\qquad D_{\delta}=\{x: \rho(x,D)<\delta\}.
		$$
		We claim that $D_{r\sqrt{\kappa}}\subset S^{-1}(E_r)$.
		
		If $z\in D_{r\sqrt{\kappa}}$, there exists $a\in D$ such that $|z-a|<r\sqrt{\kappa}$. Since $S(a)\in E$, we have
		$$
		\rho(S(z), E)\le |S(z)-S(a)|\le \frac{1}{\sqrt{\kappa}}|z-a|\le r.
		$$
		Thus $S(z)\in E_r$.
		
A direct calculation implies
		$$
		\mu(E_r)-\mu(E)
		=\gamma_2(S^{-1}(E_r))-\gamma_2(D)
		\ge\gamma_2(D_{r\sqrt{\kappa}})-\gamma_2(D).
		$$
		Thus
		$$
		\frac{\mu(E_r)-\mu(E)}r
		\ge\sqrt{\kappa}
		\frac{\gamma_2(D_{r\sqrt{\kappa}})-\gamma_2(D)}{r\sqrt{\kappa}}.
		$$
		Taking the limit inferior with respect to $r$ implies
		\begin{equation}\label{eq:boundary-comparison}
			\mu^\partial(E)\ge\sqrt{\kappa}\gamma_2^\partial(D).
		\end{equation}
		According to Bobkov \cite{bobkov-functional}, we have $ \gamma_2^\partial(D)\ge U(\gamma_2(D))$. Combining this with \eqref{eq:boundary-comparison} implies
		\begin{equation}\label{eq:ordinary-isoperimetry}
			U(\mu(E))=U(\gamma_2(D))\le\gamma_2^{\partial}(A)\le\frac{1}{\sqrt{\kappa}}\mu^{\partial}(E)\le\frac{1}{\sqrt{\kappa}}\int_{\partial E}m\,\dd\sigma_g.
		\end{equation}
		
In particular, the half-spaces $H_s=\{(x,y):x<s\}$ attain this bound, since
		\begin{equation}\label{eq:halfspace-values}
			\mu(H_s)=\Phi(\sqrt\kappa s),\qquad
			\int_{\partial{H_s}}m\,\dd\sigma_g=g_\kappa(s).		
		\end{equation}
		Thus, a direct calculation implies
		\begin{equation}\label{eq:w-value}
			\int_{\partial{H_s}}\sqrt{w}\,m\,\dd\sigma_g=g_\kappa(s)\nu(\sqrt W).
		\end{equation}
		
		Fix $v\in(0,1)$ and let $s_v=\Phi^{-1}(v)/\sqrt\kappa$.
		For sufficiently large $R$, set $q_R=\nu([-R,R])$ and choose $l_R$
		so that $\gamma_\kappa((-R,l_R))=v/q_R$. Then
		$D_R=(-R,l_R)\times(-R,R)$ satisfies $\mu(D_R)=v$ and $l_R\to s_v$.
Part (a) and Remark~\ref{prop:weight-criterion} give
$W(y)\le(2/\kappa)e^{\kappa y^2/4}$. Hence
\begin{equation}\label{eq:weighted-boundary-tail}
\sqrt{W(R)}n(R)
\le\frac{\sqrt{2/\kappa}}{\mathcal Z}
\exp\left[-\left(\frac12-\frac\kappa8\right)R^2+\kappa^2R\right]
\longrightarrow0.
\end{equation}
The same bound holds at $-R$.

		A direct calculation gives
		\begin{align}
			&\int_{\partial {D_R}}m\,\dd\sigma_g\longrightarrow g_\kappa(s_v),
			\label{eq:rectangle-P}\\
			&\int_{\partial {D_R}}\sqrt{w}m\,\dd\sigma_g\longrightarrow g_\kappa(s_v)\nu(\sqrt W).
			\label{eq:rectangle-Pw}
		\end{align}
		By using smooth procedure, for any $R>0$, there exists a sequence of smooth relatively compact domains $E_{v,j,R}$ such that
		$\mu(E_{v,j,R})=v$ and $E_{v,j,R}\rightarrow D_R(j\rightarrow\infty)$, and as $j\rightarrow\infty$,
		$$\aligned
		&\int_{\partial {E_{v,j,R}}}m\,\dd\sigma_g\longrightarrow \int_{\partial {D_R}}m\,\dd\sigma_g,
		\\
		&\int_{\partial {E_{v,j,R}}}\sqrt{w}m\,\dd\sigma_g\longrightarrow \int_{\partial {D_R}}\sqrt{w}m\,\dd\sigma_g.
		\endaligned$$
		According the above arguments and \eqref{eq:ordinary-isoperimetry}, we have $I_\mu(v)=g_\kappa(s_v)$.
		Thus \eqref{eq:minimizing-sequence} and \eqref{eq:boundary-average}
		hold with $A=\nu(\sqrt W)\le\sqrt{\nu(W)}<\infty$.
	\end{proof}
	
	\subsection{Application: Weighted and Weak Log-Sobolev Inequality}
	The regularity of the weight $w$ is given by Lemma~\ref{lem:weight-regularity}. In this subsection, we assume that $w$ is $C^1$-smooth.

	\begin{corollary}\label{cor:weighted-lsi}
		Under the assumptions of Theorem~\ref{thm:long}, the following Log-Sobolev inequality holds 
		\begin{equation}\label{eq:weighted-lsi}
			\Ent_\mu(v^2)\le2\mu(w\Gamma(v)), \quad v\in D(\Eu).
		\end{equation}
	\end{corollary}
	\begin{proof} $(1)$ First assume that $v\in C_b^1(M)$, the conclusion comes form
		Lemma \ref{l6.1} and the proof of Corollary \ref{cor:LSI1}.
		
		$(2)$ For general $v\in D(\Eu)$, we will prove the result by using the procedure of the approximation. 	
		We assume that $\mu(w\Gamma(v))<\infty$, otherwise, \eqref{eq:weighted-lsi} holds. 
First consider bounded $v\in\mathcal D(\Eu)$.
 For any fixed $R\ge1$ and define the cutoff function by
		\begin{equation}\label{eq:capacity-spatial-cutoff}
			l_R(x)=
			\begin{cases}
				1,&\rho_o(x)\le R,\\
				2-\rho_o(x)/R,&R<\rho_o(x)<2R,\\
				0,&\rho_o(x)\ge2R.
			\end{cases}
		\end{equation}
		Then $l_R$ is a Lipschitz function with compact support and satisfies $|\nabla l_R|\le R^{-1}\ind_{\{R<\rho_o<2R\}}$.
		Set $v_R=l_Rv$. Then
		\begin{align}
			\|\sqrt w\,\nabla(l_Rv-v)\|_2
			&\le\|\sqrt w(l_R-1)\nabla v\|_2
			+\|v\|_\infty\|\sqrt w\nabla l_R\|_2\notag\\
			&\le\|\sqrt w(l_R-1)\nabla v\|_2
			+\frac{\|v\|_\infty}R\left(\int_{\rho_o>R}w\dd\mu\right)^{1/2}\\
			&\le [\mu(1_{\{R<\rho_o\}}w\Gamma(v))]^{\frac12}
			+\frac{\|v\|_\infty}R\left(\int_{\rho_o>R}w\dd\mu\right)^{1/2}
			\longrightarrow0.\label{eq:weighted-cutoff}
		\end{align}
		Also, $|v_R|\le\|v\|_\infty$ and $v_R\to v$ a.s., so the relative entropy converges as well. This completes the extension.
		\end{proof}

	We now derive a weak logarithmic Sobolev inequality from the
	weighted logarithmic Sobolev inequality \eqref{eq:weighted-lsi},
	which follows from the weighted L\'evy--Gromov isoperimetric
	inequality.
	
	For $R>0$, set
	\begin{equation}\label{eq:tails}
		W(R)=\sup_{\{\rho_o\le 2R\}}w,
		\qquad
		T(R)=\int_{\{\rho_o>R\}}w\dd\mu,
		\qquad
		p(R)=\mu(\rho_o>R).
	\end{equation}
	Define $G(0)=0$ and $G(t)=t\log(1+e^2/t)$ for $t>0$, and set
	$$
	\eta(R)=\frac{20}{R^2}T(R)+G(p(R)),
	\qquad
	N(r)=\min\{n\in\{1,2,\ldots\}:\eta(n)\le r\},
	\quad r>0.
	$$
	Under the assumptions of Theorem~\ref{thm:long}, $W(R)<\infty$
	for every $R>0$ and $T(R),p(R)\to0$ as $R\to\infty$.
	Thus $\eta(R)\to0$ and $N(r)$ is well defined.
	
	\begin{theorem}\label{thm:wlsi}
		Under the assumptions of Theorem~\ref{thm:long}, the function
		\begin{equation}\label{eq:beta-rate}
			\beta(s)=320W\bigl(N(3s/14)\bigr),\qquad s>0,
		\end{equation}
		is positive and nonincreasing. Moreover,
		\begin{equation}\label{eq:wlsi}
			\Ent_\mu(v^2)
			\le \beta(s)\Eu(v,v)+s\Osc_\mu(v)^2,
			\qquad s>0,\quad v\in \mathcal{D}(\Eu)\cap L^\infty(\mu),
		\end{equation}
		where $\Osc_\mu(v)=\sup_{\mu} v
		-\inf_{\mu} v$.
	\end{theorem}
	
	\begin{proof}
		Let $E\subset\Omega\subset M$ with $\mu(\Omega)\le 1/2$.
		We use the relative capacity of \cite{cgg},
		$$
		\Capacity_\mu(E,\Omega)
		=\inf\bigl\{\Eu(v,v):v\in \mathcal{D}(\Eu),\
		\ind_E\le v\le\ind_\Omega\ \mu\text{-a.e.}\bigr\},
		$$
		and write $\Capacity_\mu(E)=\inf_{\Omega\supset E,\,\mu(\Omega)\le1/2}\Capacity_\mu(E,\Omega)$. By convention,  $\inf\varnothing=\infty$.
		
		For a test $v$ and constant $R>0$, set
		$$
		v_R=l_Rv,\qquad E_R=E\cap\{\rho_o\le R\},
		\qquad a=\mu(E_R),
		$$
		where $l_R$ is defined as
		\eqref{eq:capacity-spatial-cutoff}.
		Define $F(0)=0$ and $F(t)=t\log(1+1/(2t))$ for $t>0$. If $a=0, F(a)=0\leq\Ent_\mu(v_R^2)$.
		If $a>0$, define $
		q(x):=\ind_\Omega+\frac{1}{2a}\ind_{E_R}, x\in M
		$. For a nonnegative integrable function $H$, the entropy variational formula is
		\begin{equation}\label{eq:variational}
	    	\Ent_\mu(H)=\sup_{\psi:\,\mu(e^\psi)\le1}\mu(H\psi).
		\end{equation}
		Applying \eqref{eq:variational} with $H=v_R^2$ and
		$\psi=\psi_{\varepsilon}(x):=\log\big((q(x)+\varepsilon)/(1+\varepsilon)\big)$, we have $$
		\Ent_\mu(v_R^2)\geq \mu(v_R^2\psi)\geq \mu\Big[1_{E_R}\log\big(\frac{1+\frac1{2a}+\varepsilon}{1+\varepsilon}\big)\Big]= a\log\big(\frac{1+\frac1{2a}+\varepsilon}{1+\varepsilon}\big).
		$$
		Let $\varepsilon\downarrow0$, we obtain
		\begin{equation}\label{eq:capacity-entropy}
			F(a)\leq\Ent_\mu(v_R^2).
		\end{equation}
		
		Applying \eqref{eq:weighted-lsi} to $v_R$ and using
		\eqref{eq:capacity-entropy}, we get
		\begin{align}
			F(a)\leq\Ent_\mu(v_R^2)
			&\le 2\mu(w|\nabla v_R|^2) \notag\\
			&\le 4\mu(wl_R^2|\nabla v|^2\ind_{\rho_\leq 2R})
			+4\mu(wv^2|\nabla l_R|^2\ind_{R<\rho_o<2R}) \notag\\
			&\le 4W(R)\Eu(v,v)+\frac{4}{R^2}T(R).
			\label{eq:capacity-cutoff}
		\end{align}
		
		The function $G$ is increasing and concave. Since $G(0)=0$,
		concavity gives $G(x)+G(y)\ge G(x+y)$ for any $x,y\ge0$.
		In addition, for $0<t\le1/2$,
		$$
		\frac{G(t)}{F(t)}
		=1+\frac{\log((t+e^2)/(t+1/2))}
		{\log(1+1/(2t))}
		\le 1+\frac{\log(2e^2)}{\log 2}<5.
		$$
		By using $\mu(E)\le a+p(R)$ and \eqref{eq:capacity-cutoff},
		we obtain
		$$
		G(\mu(E))\le 5F(a)+G(p(R))
		\le 20W(R)\Eu(v,v)+\eta(R).
		$$
		Taking the infimum over $v$ and $\Omega$ yields
		\begin{equation}\label{eq:capacity}
			G(\mu(E))\le20W(R)\Capacity_\mu(E)+\eta(R).
		\end{equation}
		Applying \eqref{eq:capacity} with $R=N(r)$, we obtain
		$$
		G(\mu(E))\le 20W(N(r))\Capacity_\mu(E)+r,
		\qquad r>0.
		$$
		By \cite[Theorem~2.2]{cgg}, this implies that \eqref{eq:wlsi} holds
		with $\beta$ defined by \eqref{eq:beta-rate}.
		Finally, $N$ is nonincreasing and $W$ is nondecreasing,
		so $\beta$ is nonincreasing.
	\end{proof}
	
	\begin{example}\label{ex:subexp}
		We define the following diffusion operator on $\mathbb{R}$
		\begin{equation}\label{eq:subexp}
			L=\partial_x^2-V'(x)\partial_x,\qquad
			V(x)=8(1+x^2)^{1/4}.
		\end{equation}
		Then its symmetric invariant probability measure is $\mu(\dd x)=\mathcal{Z}^{-1}e^{-V(x)}\dd x$, where $\mathcal{Z}=\int_{\mathbb{R}}e^{-V(x)}\,dx$. The associated Bakry--\'Emery curvature
		$$
		K(x)=V''(x)=4(1+x^2)^{-7/4}\left(1-\frac{x^2}{2}\right).
		$$
		The curvature has a negative constant lower bound and tends to $0$ as $|x|\rightarrow\infty$, so Assumption (A0) holds.
		Take $h(x)=(1+x^2)^{3/4}$. Then $\mu(h)<\infty$ and
		$$
		(L-2K)h
		=\frac32(1+x^2)^{-5/4}\left(1+\frac{x^2}{2}\right)
		-\frac{8+2x^2}{1+x^2}
		\le-\frac12.
		$$
		According to \eqref{eq:weak-Lyapunov}, we have $\mu(w)<\infty$. Thus the assumptions of Theorem~\ref{thm:long} hold.
		
		Since $V(x)\sim8|x|^{1/2}$ as $|x|\to\infty$, the invariant
		measure $\mu$ has subexponential tails. 
		Thus $\mu$ does not satisfy
		the Poincar\'e inequality.
	\end{example}
	
	According to Theorem~\ref{thm:long}, Example~\ref{ex:subexp} shows that the associated weighted L\'{e}vy-Gromov isoperimetric inequality holds, but the Poincar\'e inequality fails.
	In the following proposition, we provide an addition condition related to $w$ such that the Poincar\'e inequality holds.	
	\begin{proposition}\label{prop:linear}
		Under the assumptions of Theorem~\ref{thm:long}, suppose that there exists $C>0$ such that
		$$
		w(x)\le C(1+\rho_o(x))^\alpha, \quad x\in M
		$$
		for some $0<\alpha<1$, then
		\begin{equation}\label{eq:PI}
			\Var(g)\le 2C_{PI}\Eu(g,g),\qquad g\in \mathcal{D}(\Eu).
		\end{equation}
	\end{proposition}
	
	\begin{proof}
		Define
		$$
		F(x)
		=\frac{(1+\rho_o(x))^{1-\alpha/2}-1}
		{\sqrt C\,(1-\alpha/2)},\quad x\in M.
		$$
		Then $F$ is locally Lipschitz. Since $|\nabla \rho_o|\leq1$, we have $
		w\Gamma(F)\leq1$.
		
		Let $F_N=F\wedge N$. Since $F_N$ is bounded and Lipschitz, $F_N\in\mathcal{D}(\Eu)$. Moreover, $\Gamma(F_N)\le\Gamma(F)$, and hence
		$w\Gamma(F_N)\le1$. Applying \eqref{eq:weighted-lsi} to $e^{tF_N/2}$ implies
		\begin{equation}\label{eq:Ent1}
			\Ent_\mu(e^{tF_N})
			\le \frac{t^2}{2}\mu(e^{tF_N}),
			\qquad t\in\R.
		\end{equation}
		In addition,
		\begin{equation}\label{eq:Ent2}
			\begin{split}
				\operatorname{Ent}_\mu(e^{tF_N})
				&=\mu(e^{tF_N}\log e^{tF_N})
				-\mu(e^{tF_N})\log\mu(e^{tF_N})\\
				&=t\frac{d}{dt}\mu(e^{tF_N})-\mu(e^{tF_N})\log \mu(e^{tF_N}).
			\end{split}
		\end{equation}
		According to \eqref{eq:Ent1} and \eqref{eq:Ent2}, we have
		\begin{equation}\label{eq:Herbst}
			\frac{d}{dt}\big(\frac{\log \mu(e^{tF_N})}{t}\big)=\frac{1}{t^2}\big(t\frac{d}{dt}\log \mu(e^{tF_N})-\log \mu(e^{tF_N})\big)=\frac{\operatorname{Ent}_\mu(e^{tF_N})}{t^2\mu(e^{tF_N})}\le\frac{1}{2}.
		\end{equation}
		Since $F_N$ is bounded, Taylor expansion gives $\lim_{t\downarrow0}t^{-1}\log\mu(e^{tF_N})=\mu(F_N)$. Integrating \eqref{eq:Herbst} from $0$ to $t>0$ yields
		$$
		\frac{\log \mu(e^{tF_N})}{t}-\mu(F_N)\leq \frac{t}{2}~\Leftrightarrow~\mu(e^{t(F_N-\mu(F_N))})\leq e^{\frac{t^2}{2}},\qquad t\geq0.
		$$
		Applying the same argument to $-F_N$, we obtain
		\begin{equation}\label{eq:herbst}
			\mu(e^{t(F_N-\mu(F_N))})\leq e^{\frac{t^2}{2}},\qquad t\in\R.
		\end{equation}
		Choosing $R_0\in\mathbb{R}$ such that
		\begin{equation}\label{eq:4.52}\mu(\rho_o\le R_0)>3/4.\end{equation}
		Let $B_0:=\{x:\rho_o(x)\leq R_0\}$.
		Then
		$$F_N(x)\leq C_{R_0},\quad \forall~x\in B_0,$$
		where $C_{R_0}:=\frac{(1+R_0)^{1-\alpha/2}-1}
		{\sqrt C\,(1-\alpha/2)}$.
		By Markov's inequality and \eqref{eq:herbst}, for any $r>0$,
		\begin{equation}\label{eq:4.11.1}
			\mu(F_N\le \mu(F_N)-r)
			\le\inf_{t>0}e^{-tr+t^2/2}
			=e^{-r^2/2}.
		\end{equation}
		By Chebyshev's inequality and \eqref{eq:herbst}, for any $r>0$,
		\begin{equation}\label{eq:4.54}
			\mu(F_N-\mu(F_N)\geq r)
			\leq e^{-r^2/2}.
		\end{equation}
		Thus
		\begin{equation}\label{eq:uniform}
			\mu(F_N)\le C_{R_0}+\sqrt{2\log2}.
		\end{equation} In fact,
		if $\mu(F_N)>C_{R_0}+\sqrt{2\log2}$, then $B_0\subset\{F_N\leq C_{R_0}\}
		\subset\{F_N\leq \mu(F_N)-\sqrt{2\log2}\}$. Then by \eqref{eq:4.11.1} we get
		$$
		\mu(B_0)
		\le\mu\big(F_N\le \mu(F_N)-\sqrt{2\log2}\big)
		\le\frac12.
		$$
		This is a contradiction with \eqref{eq:4.52}.
		
		Since $F_N\uparrow F$, Monotone convergence theorem and \eqref{eq:uniform} give $\mu(F)=\lim_{N\to\infty}\mu(F_N)<\infty$.
		By \eqref{eq:4.11.1}, \eqref{eq:4.54} and Fatou lemma, we obtain $\mu(|F-\mu(F)|\ge r)\le2e^{-r^2/2}$.
		Thus there exists a $\delta_0>0$ such that $\mu(e^{\delta_0F^2})<\infty$. Since
		$F^2\asymp \rho^{2-\alpha}$ as $\rho\to\infty$, 
there exists a sufficiently small $\delta>0$ such that

		$$
		Q_0:=\mu(e^{\delta\rho^{2-\alpha}})<\infty.
		$$
Thus, by chebyshev inequality, we have
\begin{equation}\label{eq:small}
			\mu(\rho>R)\leq Q_0e^{-\delta R^{2-\alpha}}.
		\end{equation}
Combing this with $w(x)\le C(1+\rho(x))^\alpha$, we obtain
\begin{equation}\label{eq:T}
		T(R)=\int_{\rho>R}w\dd\mu
		\le C\int_{\rho>R}(1+\rho)^\alpha\dd\mu
		\le C'e^{-\frac{\delta}{2}R^{2-\alpha}}
	\end{equation}
for some constant $C'$ independent of $R$.
		Since $G(u)=u\log(1+e^2/u)$ satisfies
		$G(u)\lesssim u\log(1/u)$ for $0<u\le1/2$.  From \eqref{eq:small} and \eqref{eq:small}, we obtain
		$$
		\eta(R)=\frac{20}{R^2}T(R)+G(p(R))
		\le C''e^{-cR^{2-\alpha}}
		$$
for some $C''>0$.
		Hence
		$$
		N(r):=\min\{n\ge1:\eta(n)\le r\}
		\le C\left(1+\log(C'/r)\right)^{\frac{1}{2-\alpha}}.
		$$
		Together with $W(R)\le C(1+2R)^\alpha$, we have
		\begin{equation}\label{eq:rate-estimate}
			\beta(s)
			\le C_1\left\{1+\bigl[\log(C_2/s)\bigr]^{\frac{\alpha}{2-\alpha}}\right\}
		\end{equation}
		for some constants $C_1,C_2,s_0>0$ and all $0<s<s_0$, where $\beta(s)$ is defined as \eqref{eq:beta-rate}.
		According to \cite[Lemma 2.4]{chen-li-wu}, \eqref{eq:PI} holds.
	\end{proof}
	
	\section{Weak isoperimetric inequality}\label{sec:weak-iso-equivalence}
	For $f\in C_b^1(M;[0,1])$, define
	\begin{equation}\label{eq:weak-iso-definitions}
		\begin{aligned}
			&D_U(f)= U(\mu (f))-\mu(U(f)),~~~M_U(f)= \mu(U(f)),~~~M_w(f) = \mu\bigl(wU(f)\bigr),\\
			&I_w(f)= \mu\left(\frac{w\Gamma(f)}{U(f)}\right),~~~~~~~~~~~
			 I_U(f) = \mu\!\left(\frac{\Gamma(f)}{U(f)}\right).
		\end{aligned}
	\end{equation}
	We also define $I_w$ and $I_U$ to be zero on $\{f=0\}\cup\{f=1\}$. By concavity of $U$,
	$D_U(f)\ge0$.
	
	We say that the invariant measure $\mu$ satisfies a weak isoperimetric inequality if there exists a non-increasing function $\beta_*\,:\,(0,+\infty)\longrightarrow\mathbb{R}^+$, such that for all $r>0$ and every $f\in C_b^1(M;[0,1])$,
	\begin{equation}\label{eq:weak-iso-scalar}
		D_U(f)\le C\beta_*(r)I_w(f)+rM_U(f).
	\end{equation}	
	
	Let us first state the following lemma before introducing the main result of this part.
	
	\begin{lemma}\label{lem:boundary-layer}
		Let $\mu=m\dd\vol_g$ be a probability measure with smooth positive density, let
		$w>0$ continuous with $\mu(w)<\infty$, and let $E$ be a relatively compact smooth open set.
		For any smooth $h>0$ on $\partial E$, there exists a bounded smooth defining function $s$ with compactly supported gradient and
		$|\nabla s|=h$ on ${\partial E}$. For every $f_\varepsilon=\Phi(s/\varepsilon)$ and
		$a\in\{1,w\}$, we have
		\begin{align}
			D_U(f_\varepsilon)&\longrightarrow U(\mu(E)),\notag\\
			\varepsilon^{-1}\mu(aU(f_\varepsilon))&\longrightarrow
			\int_{\partial E} \frac{a}{h}m\dd\sigma_g,\label{eq:boundary-layer-a}\\
			\varepsilon\mu\left(\frac{a\Gamma(f_\varepsilon)}{U(f_\varepsilon)}\right)&\longrightarrow
			\int_{\partial E} ahm\dd\sigma_g.\notag
		\end{align}
	\end{lemma}
	\begin{proof}
		In inward normal coordinates $(y,t)$ put $s(y,t)=th(y)$ near $\partial E$ and extend by nonzero constants away from the tubular neighborhood, using a smooth cutoff preserving the sign of $t$. Then
		$$
		f_\varepsilon\to\ind_E\quad\mu\text{-a.e.},\qquad
		U(f_\varepsilon)=\varphi(s/\varepsilon),\qquad
		\Gamma(f_\varepsilon)=\varepsilon^{-2}U(f_\varepsilon)^2\Gamma(s).
		$$
		For $\delta>0$ sufficiently small, the co-area formula gives
		\begin{align*}
			\frac1\varepsilon\mu(aU(f_\varepsilon))
			&=\int_{|z|<\delta/\varepsilon}\varphi(z)
			\int_{s=\varepsilon z}\frac{am}{|\nabla s|}\dd\sigma_g\dd z+o(1),\\
			\varepsilon\mu\left(\frac{a\Gamma(f_\varepsilon)}{U(f_\varepsilon)}\right)
			&=\int_{|z|<\delta/\varepsilon}\varphi(z)
			\int_{s=\varepsilon z}a|\nabla s|m\dd\sigma_g\dd z+o(1).
		\end{align*}
		The last terms are $O(\varepsilon^{-1}e^{-\delta^2/(2\varepsilon^2)})$ since
		$\mu(a)<\infty$ and $\|\nabla s\|_\infty<\infty$.
		The level integrals are continuous and bounded near zero. \eqref{eq:boundary-layer-a} come from the dominated convergence.
	\end{proof}
	
	\begin{theorem}\label{thm:weak-iso-equivalence}
		Assume that
		$\mu=m\dd\vol_g$ a probability measure with smooth positive density $m$, and
		$w$ a strictly positive continuous function with $\mu(w)<\infty$.
		Fix $C>0$. The following statements are equivalent:
		\begin{enumerate}
			\item[(1)] For every $f\in C_b^1(M;[0,1])$,
			\begin{equation}\label{eq:weak-iso-bobkov}
				U(\mu(f))\le\mu\Big[\sqrt{U(f)^2+Cw\Gamma(f)}\Big].
			\end{equation}
			\item[(2)] For every $f\in C_b^1(M;[0,1])$ and $r>0$, the invariant measure $\mu$ satisfies \eqref{eq:weak-iso-scalar} with
			$$
			\beta_*(r)=\frac{1+r-\sqrt{r(r+2)}}{2}
			=\frac{1}{2(1+r+\sqrt{r(r+2)})}.
			$$
			In particular, $\beta_*(0+)=1/2$ and $\beta_*(r)\sim(4r)^{-1}$ as
			$r\to\infty$.
		\end{enumerate}
	\end{theorem}
	
	\begin{proof}
		$(1)\Rightarrow(2)$. For $a>0$, $b\ge0$ and $\lambda>1$,
		$$
		\sqrt{a^2+b}-a\le\frac{b}{2\lambda a}
		+\frac{(\lambda-1)^2}{2\lambda}a.
		$$
		Writing $r=\frac{(\lambda-1)^2}{2\lambda}$ gives
		$1/(2\lambda)=\beta_*(r)$. Apply this inequality with
		$a=U(f)$ and $b=Cw\Gamma(f)$ and integrate. On $\{U(f)=0\}$,
		$\Gamma(f)=0$, so the inequality follows by continuity.
		
		$(2)\Rightarrow(1)$. For any a relatively compact smooth open set $E$ and any a smooth $h>0$ on $\partial E$, by lemma \ref{lem:boundary-layer}, there exist a family of functions $f_\varepsilon$ satisfy with \eqref{eq:boundary-layer-a}. Fix $k>0$ and apply \eqref{eq:weak-iso-scalar}
		to $f_\varepsilon$ with $r=k/\varepsilon$. Then
		$$
		D_U(f_\varepsilon)
		\le C\frac{\beta_*(k/\varepsilon)}{\varepsilon}
		\bigl(\varepsilon I_w(f_\varepsilon)\bigr)
		+k\frac{M_U(f_\varepsilon)}{\varepsilon}.
		$$
		Since $r\beta_*(r)\to1/4$ as $r\to\infty$,
		$$
		\frac{\beta_*(k/\varepsilon)}{\varepsilon}
		\longrightarrow\frac1{4k}.
		$$
		By Lemma~\ref{lem:boundary-layer}, letting $\varepsilon\downarrow0$
		and then taking the infimum over $k>0$, we obtain
		$$
		U(\mu(E))^2\le C
		\left(\int_{\partial E}h^{-1}m\,\dd\sigma_g\right)
		\left(\int_{\partial E}whm\,\dd\sigma_g\right).
		$$
		Choose smooth positive $h_n\to w^{-1/2}$ uniformly on $\partial E$.
		Letting $n\to\infty$ gives
		\begin{equation}\label{eq:weak-iso-perimeter}
			U(\mu(E))\le\sqrt C\,\int_{\partial E}\sqrt{w}\,m\,\dd\sigma_g,
		\end{equation}
		Applying Lemma~\ref{lem:weighted-comparison} with
		$\eta=\mu$ and $b=\sqrt{Cw}$, \eqref{eq:weak-iso-bobkov} holds.
	\end{proof}
	
	\begin{corollary}\label{cor:entropy-information}
		Under the assumptions of Theorem~\ref{thm:weak-iso-equivalence},
suppose that either of its equivalent statements holds. Then

		for every $f\in C_b^1(M;[0,1])$,
		\begin{equation}\label{eq:product}
			D_U(f)^2\le C M_w(f)I_U(f).
		\end{equation}
		At points where $f=0$ or $f=1$, define $\Gamma(f)/U(f)=0$.
	\end{corollary}
	\begin{proof}
		Appplying $\sqrt{a^2+b}-a\le\sqrt b$ to \eqref{eq:weak-iso-bobkov} with $a=U(f)$ and $b=Cw\Gamma(f)$
		, we get
		$$
		D_U(f)\le\sqrt C\,\mu(\sqrt{w\Gamma(f)}).
		$$
		The Cauchy--Schwarz inequality gives
		$$
		\mu(\sqrt{w\Gamma(f)})^2
		\le\mu(wU(f))\mu\!\left(\frac{\Gamma(f)}{U(f)}\right)
		=M_w(f)I_U(f),
		$$
		which proves the assertion.
	\end{proof}

	\begin{remark}
		\begin{enumerate}
			\item[(1)] The profile $\beta_*$ is universally sharp. In the standard one-dimensional
			Gaussian space with $w=1$, take $f(x)=\Phi(cx)$, $c>0$. Then
			$I_w(f)=c^2M_U(f)$ and $U(\gamma_1 f)=\sqrt{1+c^2}M_U(f)$.
			Consequently, any universal coefficient $\beta(r)$ in
			\eqref{eq:weak-iso-scalar} with $C=1$ satisfies
			$$
			\beta(r)\ge\sup_{q>0}\frac{\sqrt{1+q}-1-r}{q}=\beta_*(r).
			$$
			The maximum is attained at $\sqrt{1+q}=1+r+\sqrt{r(r+2)}$.
			Under Theorem~\ref{thm:long} and Lemma~\ref{lem:weight-regularity}, \eqref{eq:weak-iso-scalar}
			holds with $C=1$.
			\item[(2)] Corollary~\ref{cor:entropy-information} gives a
			quadratic entropy--information bound associated with the weighted
			L\'evy--Gromov isoperimetric inequality.
		\end{enumerate}		
	\end{remark}
	
	\section{Appendix}
\begin{lemma}\label{l6.1}
Let $\ell_\varepsilon=\sqrt{2\log(1/\varepsilon)}$,
$\varepsilon\in(0,1)$. If $0<c_0\le g\le C_0<\infty$, then
$$
\lim_{\varepsilon\downarrow0}
\frac{\ell_\varepsilon}{\varepsilon}
\bigl[U(\varepsilon P_tg)-P_tU(\varepsilon g)\bigr]
=
P_t(g\log g)-(P_tg)\log(P_tg),
$$
uniformly over all $g$ with values in $[c_0,C_0]$.
\end{lemma}

\begin{proof}
By the property of Gaussian-tail asymptotics, we know that for any enough small $\varepsilon$,
$$
U(\varepsilon z)
=zU(\varepsilon)
-\frac{\varepsilon}{\ell_\varepsilon}z\log z
+o(\varepsilon/\ell_\varepsilon),
$$
uniformly for $z\in[c_0,C_0]$. Since
$c_0\le P_tg\le C_0$,
$$
\begin{aligned}
U(\varepsilon P_tg)
&=(P_tg)U(\varepsilon)
-\frac{\varepsilon}{\ell_\varepsilon}
  (P_tg)\log(P_tg)
+o(\varepsilon/\ell_\varepsilon),\\
P_tU(\varepsilon g)
&=(P_tg)U(\varepsilon)
-\frac{\varepsilon}{\ell_\varepsilon}
  P_t(g\log g)
+o(\varepsilon/\ell_\varepsilon).
\end{aligned}
$$
Thus,
$$
\frac{\ell_\varepsilon}{\varepsilon}
\bigl[U(\varepsilon P_tg)-P_tU(\varepsilon g)\bigr]
=
P_t(g\log g)-(P_tg)\log(P_tg)+\frac{\ell_\varepsilon}{\varepsilon}o(\varepsilon/\ell_\varepsilon).$$
Taking the limitation in the above equation proves the assertion.
\end{proof}

\begin{lemma}\label{lem:set}
Let $\eta$ be a probability measure and $\nu$ a finite measure,
both absolutely continuous with respect to Riemannian volume,
with $\nu\sim\eta$. Suppose that
\begin{equation}\label{eq:first-order-set}
U(\eta (f))
\le \eta(U(f))+\int_M|\nabla f|\dd\nu,
\qquad f\in C_b^1(M;[0,1]).
\end{equation}
Then
$$
U(\eta(E))\le\nu^\partial(E),
\qquad E\in\mathcal B(M),
$$
where
$$
E_r=\{x\in M:\rho(x,E)<r\},\qquad
\nu^\partial(E)
=\liminf_{r\downarrow0}
  \frac{\nu(E_r)-\nu(E)}r.
$$
\end{lemma}

\begin{proof}
For every Lipschitz continuous $f:M\to[0,1]$, there exists a sequence of
$f_j\in C_b^1(M;[0,1])$ such that
$$
f_j\to f,\qquad
\nabla f_j\to\nabla f\quad\vol_g\text{-a.e.},\qquad
\sup_j\|\nabla f_j\|_\infty<\infty.
$$
According the dominated convergence theorem,
\eqref{eq:first-order-set} holds for $f$.

For nonempty closed $E$, set
$$
f_\varepsilon
=\left(1-\frac{\rho(\,\cdot\,,E)}{\varepsilon}\right)_+.
$$
Then
$$
f_\varepsilon\to\ind_E,\qquad
|\nabla f_\varepsilon|
\le\varepsilon^{-1}\ind_{E_\varepsilon\setminus E}
\quad\vol_g\text{-a.e.},
$$
and hence
$$
U(\eta (f_\varepsilon))
\le\eta(U(f_\varepsilon))
+\frac{\nu(E_\varepsilon)-\nu(E)}{\varepsilon}.
$$
Since $U(0)=U(1)=0$, the dominated convergence theorem gives
$$
U(\eta(E))\le\nu^\partial(E).
$$

For arbitrary nonempty $E\in\mathcal B(M)$, let
$F=\overline E$. Since $E_r=F_r$,
$$
\frac{\nu(E_r)-\nu(E)}r
=
\frac{\nu(F_r)-\nu(F)}r
+\frac{\nu(F\setminus E)}r.
$$
If $\eta(F\setminus E)>0$, then
$\nu(F\setminus E)>0$ and $\nu^\partial(E)=\infty$.
Otherwise,
$$
\eta(E)=\eta(F),\qquad
\nu^\partial(E)=\nu^\partial(F),
$$
and the closed-set case applies.
The case $E=\varnothing$ is immediate.
\end{proof}

\begin{remark}
For $\nu=c\eta$, $c>0$, the corresponding implication from
functional to set isoperimetry is contained in
\cite[Proposition~5]{barthe-maurey}.
Lemma~\ref{lem:set} allows distinct equivalent measures
$\eta$ and $\nu$.
\end{remark}

\begin{lemma}\label{lem:weighted-comparison}
Let $\eta=m\dd\vol_g$ be a probability measure, where
$m>0$ is locally H\"older continuous.
Let $b>0$ be a continuous function on $M$ with $\eta(b)<\infty$.
Suppose that
$$
U(\eta(E))
\le P_b(E):=\int_{\partial E}bm\dd\sigma_g
$$
for every relatively compact smooth domain $E$.
Then
\begin{equation}\label{eq:weight-beta}
U(\eta (f))
\le
\int_M\sqrt{U(f)^2+b^2|\nabla f|_g^2}\dd\eta,
\qquad f\in C_b^1(M;[0,1]).
\end{equation}
\end{lemma}

\begin{proof}
For a set $E$ of locally finite perimeter, write
$$
P_b(E)
=\int_{\partial^*E}bm\dd\mathcal H_g^{n-1},
\qquad n=\dim M,
$$
where $\partial^*E$ denotes the reduced boundary of $E$,
and $\mathcal H_g^{n-1}$ is the $(n-1)$-dimensional
Hausdorff measure induced by $g$.
And set $P_b(E)=\infty$ otherwise.

We first extend the hypothesis to Borel sets.
Choose compactly supported Lipschitz cutoffs $\chi_R$ with
$$
0\le\chi_R\le1,\qquad
\chi_R\to1,\qquad
|\nabla\chi_R|_g\le R^{-1}.
$$
For $P_b(E)<\infty$, the BV product rule gives
$$
\int_M bm\,\dd|D(\chi_R\ind_E)|
\le P_b(E)+R^{-1}\eta(b).
$$
Since $bm$ is positive and continuous, local BV smoothing,
followed by the co-area formula and a diagonal argument,
yields relatively compact smooth domains $E_j$ such that
$$
\eta(E_j\triangle E)\to0,\qquad
\limsup_{j\to\infty}P_b(E_j)\le P_b(E).
$$
The hypothesis and continuity of $U$ imply
\begin{equation}\label{eq:weighted-bv-iso}
U(\eta(E))\le P_b(E),
\qquad E\in\mathcal B(M).
\end{equation}

Fix $\delta>0$. Choose $\beta_\delta\in C^\infty(M)$ with
$$
b\le\beta_\delta\le(1+\delta)b,
$$
and equip $M$ with the conformal metric
$$
g_\delta=\beta_\delta^{-2}g.
$$
Then
$$
\dd\vol_{g_\delta}
=\beta_\delta^{-n}\dd\vol_g,\qquad
\eta=m\beta_\delta^n\dd\vol_{g_\delta},\qquad
|\nabla f|_{g_\delta}
=\beta_\delta|\nabla f|_g.
$$
The corresponding $\eta$-weighted perimeter satisfies
$$
P_\delta(E)
=\int_{\partial^*E}\beta_\delta m
  \dd\mathcal H_g^{n-1}
\ge P_b(E).
$$
Let $\eta_\delta^\partial$ denote the outer Minkowski
boundary measure associated with $g_\delta$.
The perimeter--Minkowski comparison and
\eqref{eq:weighted-bv-iso} yield
$$
\eta_\delta^\partial(E)
\ge P_\delta(E)
\ge U(\eta(E)),
\qquad E\in\mathcal B(M).
$$
Applying \cite[Proposition~5]{barthe-maurey} on
$(M,g_\delta,\eta)$ gives
$$
U(\eta (f))
\le
\int_M
\sqrt{U(f)^2+\beta_\delta^2|\nabla f|_g^2}\dd\eta.
$$

If $\eta(b|\nabla f|_g)=\infty$, the conclusion is immediate.
Otherwise, for $0<\delta\le1$,
$$
\sqrt{U(f)^2+\beta_\delta^2|\nabla f|_g^2}
\le \|U\|_\infty+2b|\nabla f|_g\in L^1(\eta).
$$
Dominated convergence as $\delta\downarrow0$ proves
\eqref{eq:weight-beta}.
\end{proof}

\begin{remark}
For $\eta=\gamma_n$ and $b=1$, \eqref{eq:weight-beta}
is Bobkov's inequality~\cite{bobkov-functional}. For constant $b$, the corresponding equivalence between Gaussian
set and functional isoperimetric inequalities is established in
\cite[Proposition~5]{barthe-maurey}.
Lemma~\ref{lem:weighted-comparison} permits a variable weight $b$.
\end{remark}

\end{document}